\documentclass[reqno,12pt]{amsart}
\usepackage{amsmath,amsthm,amssymb,mathtools,geometry,xcolor,enumerate,hyperref,esint}
\IfFileExists{bbold.sty}{\usepackage{bbold}\newcommand{\indicator}{\mathbb{1}}}
  {\newcommand{\indicator}{\mathbf{1}}}

\usepackage{verbatim}

\newtheorem{thm}{Theorem}
\newtheorem{prop}[thm]{Proposition}
\newtheorem{lem}[thm]{Lemma}
\newtheorem{cor}[thm]{Corollary}
\newtheorem{conj}[thm]{Conjecture}
\newtheorem{ex}[thm]{Example}

\theoremstyle{definition}
\newtheorem{defn}[thm]{Definition}
\newtheorem{rem}[thm]{Remark}

\renewcommand{\d}{\partial}
\newcommand{\dbar}{\overline{\partial}}
\newcommand{\ddbar}{\sqrt{-1}\d\overline{\d}}
\newcommand{\db}{\d_b}
\newcommand{\dbarb}{\dbar_b}
\newcommand{\ddbarb}{\sqrt{-1}\db\dbarb}

\newcommand{\nddbarb}{\frac{\sqrt{-1}}{2\pi}\db\dbarb}

\renewcommand{\[}{\begin{equation}}
	\renewcommand{\]}{\end{equation}}

\newcommand{\al}{\alpha}
\newcommand{\be}{\beta}
\newcommand{\ga}{\gamma}
\newcommand{\la}{\lambda}

\newcommand{\Ga}{\Gamma}

\newcommand{\vp}{\varphi}
\newcommand{\vep}{\varepsilon}

\newcommand{\RR}{\mathbb{R}}
\newcommand{\CC}{\mathbb{C}}

\newcommand{\sH}{\mathcal{H}}
\newcommand{\sD}{\mathcal{D}}

\newcommand{\Nu}{\mathcal{V}}
\newcommand{\sW}{\mathcal{W}}
\newcommand{\sG}{\mathcal{G}}
\newcommand{\sL}{\mathcal{L}}

\newcommand{\sJ}{\mathcal{J}}

\newcommand{\sO}{\mathcal{O}}

\newcommand{\sF}{\mathcal{F}}

\newcommand{\ii}{\sqrt{-1}}
\newcommand{\Div}{\operatorname{Div}}

\numberwithin{equation}{section}
\counterwithin{thm}{section}

\counterwithin*{case}{thm}

\hypersetup{
	colorlinks=true,
	linkcolor=blue,
	citecolor=red,
	urlcolor=magenta
}
\allowdisplaybreaks

\author{P. Sivaram}

\address{P. Sivaram \\  Institut for Matematik, Aarhus University, Ny Munkegade 118, 8000, Aarhus C, Denmark. }
\email{sivaram@math.au.dk}

\begin{document}
\title[Numerical Characterization of the Transverse K\"ahler Cone]{Numerical Characterization of the Transverse K\"ahler Cone of a Sasaki Manifold}

\begin{abstract}
	We prove that the numerically positive cone is precisely the transverse K\"ahler cone of a Sasaki manifold. As an application, we also characterize the transverse nef cone and its dual.
\end{abstract}

\maketitle

\section{Introduction}

A basic question in K\"ahler geometry is whether a given real
$(1,1)$-class on a compact complex manifold admits a K\"ahler
representative. In the projective setting, the Nakai--Moishezon
criterion answers this question for the first Chern class of a line
bundle: a line bundle $L$ is ample if and only if
\[
    \int_V c_1(L)^{\dim_{\mathbb C} V} > 0
\]
for every positive-dimensional irreducible subvariety $V$. On a
compact K\"ahler manifold $X$, the theorem of Demailly and
P\u{a}un~\cite{DP} gives a corresponding criterion for
real $(1,1)$-classes. Consider the set of classes whose top
self-intersection on every positive-dimensional irreducible analytic
subset of $X$ is strictly positive. The K\"ahler cone is precisely
the connected component of this set containing a fixed K\"ahler
class.

We consider the corresponding question on a compact Sasaki manifold.
Sasaki introduced these odd-dimensional analogues of K\"ahler manifolds in 1960~\cite{sasaki}.
A Riemannian manifold $(S,g)$ is Sasakian if its metric cone
$$
  \bigl(C(S),\bar g\bigr)
  =\bigl((0,\infty)\times S,\,dr^2+r^2g\bigr)
$$
is K\"ahler. Sasaki geometry arises naturally in the study of links of tangent cones of noncollapsed Gromov--Hausdorff limits of K\"ahler--Einstein Fano manifolds~\cite{DS} and in the AdS/CFT correspondence~\cite{Mal,KW}.

Let $(S^{2n+1},\xi,\eta,\Phi,g)$ be a compact, connected Sasaki manifold, and let $\mathcal F_\xi$ denote its Reeb foliation. The Reeb flow consists of isometries, and its closure in the isometry group is a torus. The structure is \emph{regular} if the flow defines a free circle action, or equivalently, if all Reeb orbits are closed with the same minimal period. It is \emph{quasi-regular} if the flow defines a locally free circle action. In this case all orbits are closed, and their minimal periods may differ. The structure is \emph{irregular} if some Reeb orbit is not closed. The dimension of the torus obtained by closing the Reeb flow is called the rank of the Sasakian structure.

The local leaf spaces of $\mathcal F_\xi$ carry a K\"ahler structure whose K\"ahler forms pull back to the basic form $\omega=\frac12 d\eta$ on $S$~\cite{FOW}. Throughout the paper, we fix both the Reeb foliation and its transverse complex structure. The transverse K\"ahler cone $\mathcal K_\xi$ consists of the classes in $H_B^{1,1}(S,\mathbb R)$ that admit a smooth, closed, basic representative which is positive on the normal bundle of $\mathcal F_\xi$. We ask how to recognize these classes from their intersection numbers.

The regular case suggests which intersection numbers to consider. In this case the Reeb flow defines a circle bundle $\pi\colon S\to X$ over a compact K\"ahler manifold, and the basic forms on $S$ are precisely the pullbacks of forms on $X$. If $Z\subseteq X$ is an irreducible analytic subset of complex dimension $p$ and $\beta$ is a smooth closed real $(1,1)$-form on $X$, then integration along the Reeb fibres gives
$$
    \int_{\pi^{-1}(Z_{\mathrm{reg}})}
        \eta\wedge(\pi^*\beta)^p
    =
    \ell_\xi\int_{Z_{\mathrm{reg}}}\beta^p,
$$
where $\ell_\xi$ is the common period of the Reeb orbits. Thus the intersection numbers on $X$ can be read directly on $S$. A similar interpretation holds in the quasi-regular case, where the leaf space is a K\"ahler orbifold~\cite{Sp11}. For an irregular Reeb flow, the leaf space need not be Hausdorff. The expression on the left nevertheless has an intrinsic meaning whenever the domain
of integration is a closed foliated analytic subset of $S$.

More precisely, a foliated analytic subset $V\subseteq S$ is a closed union of leaves which, in each foliated chart, is the inverse image of an analytic subset of the local leaf space. Suppose that $V$ is irreducible and has transverse complex dimension $p$. Its regular locus $V_{\mathrm{reg}}$ then has real dimension $2p+1$. For $\alpha\in H_B^{1,1}(S,\mathbb R)$, choose a smooth closed basic representative $\theta$ and set $$
    I_V(\alpha)
    = \int_{V_{\mathrm{reg}}}\theta^p\wedge\eta.
$$
The integral depends only on the basic cohomology class of $\theta$. If $\alpha$ is a transverse K\"ahler class, we may choose $\theta$ to be transversely positive. Its restriction to the transverse tangent spaces of $V_{\mathrm{reg}}$ is then positive as well, so $I_V(\alpha)>0$.

Let $\mathcal V_\xi$ denote the family of irreducible closed foliated subvarieties of positive transverse complex dimension, including $S$. We call
$$
 \mathcal P_\xi
   =\{a\in H_B^{1,1}(S,\RR): I_V(a)>0\text{ for all }V\in\mathcal V_\xi\}
$$
the \emph{numerically positive cone}. The transverse K\"ahler cone is
$$
 \mathcal K_\xi
 =\{[\alpha]\in H_B^{1,1}(S,\RR):
  \alpha+\ddbarb\varphi>0\text{ for some }\varphi\in C_B^\infty(S,\RR)\}.
$$
Our main result gives a numerical criterion for membership in $\mathcal K_\xi$ and its closure.

\begin{thm}\label{thm:main theorem 1}
Let $(S,\sF,\eta)$ be a compact, connected Sasaki manifold. Then $\mathcal K_\xi=\mathcal P_\xi$. More precisely, for $a\in H_B^{1,1}(S,\RR)$ the following characterizations hold.
\begin{enumerate}[(1)]
 \item The class $a$ is transverse K\"ahler if and only if $I_Y(a)>0$ for every $Y\in\mathcal V_\xi$.
 \item The class $a$ is transverse nef if and only if $I_Y(a)\geq 0$ for every $Y\in\mathcal V_\xi$.
\end{enumerate}
\end{thm}

We first establish the connected-component characterization.
\begin{thm}\label{main theorem}
Let $(S,\sF,\eta)$ be a compact, connected Sasaki manifold. The transverse K\"ahler cone $\mathcal K_\xi$ is the connected component of $\mathcal P_\xi$ containing $[\tfrac12 d\eta]$.
\end{thm}

The numerical characterization of the transverse K\"ahler cone naturally raises the question of whether an analogous result holds for general homologically orientable transversely K\"ahler manifolds. Motivated by the theorem of Demailly and P\u{a}un~\cite{DP}, we propose the following conjecture.

Let $(M,\sG)$ be a compact, homologically orientable transversely K\"ahler manifold of transverse complex dimension $n$, with a characteristic leafwise volume form $\sigma$ satisfying the basic Stokes formula. Define
$$
\mathcal P_{\sG}
=
\left\{
[\al]\in H_B^{1,1}(M,\RR):
\int_Y\al^p\wedge\sigma>0,\quad
\forall\,Y\in\mathcal V_{\sG}
\right\},
$$
where $\mathcal V_{\sG}$ denotes the family of irreducible
foliated subvarieties $Y\subseteq M$ of transverse dimension
$p=\dim Y\ge1$, including $Y=M$.

\begin{conj}
Let $(M,\sG)$ be a compact, homologically orientable transversely K\"ahler manifold. Then its transverse K\"ahler cone $\mathcal K_{\sG}$ is the connected component of $\mathcal P_{\sG}$ containing a transverse K\"ahler class.

Moreover, if $(M,\sG)$ admits a positive basic holomorphic line bundle, then we conjecture the stronger equality
$$
\mathcal K_{\sG}=\mathcal P_{\sG}.
$$
\end{conj}

Theorem~1.1 establishes the stronger equality for compact Sasaki manifolds, including irregular ones. The equivariant transverse blow-ups considered in Section~2.2 provide natural examples of homologically orientable transversely K\"ahler manifolds with positive basic line bundles which need not be Sasakian.

Thus these resolutions satisfy the geometric hypotheses of the stronger conjecture and provide a natural setting in which to investigate the numerical characterization beyond Sasaki manifolds. Establishing the equality of the transverse K\"ahler and numerical cones in this more general setting remains an interesting question.

Theorem \ref{main theorem} yields the following criterion involving a fixed transverse K\"ahler form.
\begin{thm}
Let $(S,\sF,\eta)$ be a compact, connected Sasaki manifold, let $\omega$ be a transverse K\"ahler form, and let $[\alpha]\in H_B^{1,1}(S,\RR)$. The following conditions are equivalent.
\begin{enumerate}[(i)]
 \item The class $[\alpha]$ is transverse K\"ahler.
 \item For every $Y\in\mathcal V_\xi$ of transverse dimension $p$ and every $1\leq k\leq p$,
 $$\int_Y\alpha^k\wedge\omega^{p-k}\wedge\eta>0.$$
 \item For every $Y\in\mathcal V_\xi$ of transverse dimension $p$ and every $t\geq 0$,
 $$\int_Y(\alpha+t\omega)^p\wedge\eta>0.$$
\end{enumerate}
\end{thm}

Section~\ref{sec:num cr} also characterizes the transverse nef cone $\overline{\mathcal K}_\xi$ and its dual $\overline{\mathcal K}_\xi^\vee$.

The role of intersection numbers also arises in the study of fully nonlinear equations in transverse K\"ahler geometry. In a related work~\cite{SiGMA}, we investigate the generalized Monge--Amp\`ere equation on compact Sasaki manifolds and its solvability in terms of numerical conditions involving foliated subvarieties.

\subsection*{Conventions}
We write $\mathcal G$ for a Riemannian foliation with transverse complex structure on a compact manifold $M$, and $T\mathcal G$ for its tangent bundle. In arguments involving torus averaging, we assume that the leafwise flows defining the foliation generate a subgroup with compact torus closure $\mathbb T$. Its elements act by isometries of a bundle-like metric and preserve the transverse complex structure. For a compact Sasaki manifold we take the closure of the Reeb flow. For transverse integration we choose a characteristic leafwise volume form $\sigma$ for which the basic Stokes formula holds, namely $\int_M d_b\beta\wedge\sigma=0$ in complementary degree. On a Sasaki manifold we take $\sigma=\eta$. The dimension of a foliated subvariety always means its transverse complex dimension. Integrals over a singular subvariety are taken on its regular locus. The manifolds $S$ and $M$ are assumed to be compact and connected unless otherwise specified.

\subsection*{Acknowledgments}
The author would like to thank Ved Datar for numerous insightful discussions on Sasaki manifolds. We would also like to thank Indranil Biswas for helpful discussions. This work was supported by the Villum Foundation, grant no. 60786.

\subsection*{Disclosure of generative AI use:}
The author used AI for proofreading and improving the presentation.

\section{Preliminaries}
We recall the notions used below and prove a basic Poincar\'e--Lelong formula for Sasaki manifolds. For background on Sasaki geometry, see~\cite{BG08,BHT,FOW,HL,RP}. For foliations, see~\cite{Mol}.
\begin{defn}\label{foliation}
\begin{enumerate}
\item A \emph{$k$-dimensional foliation} on a manifold $X$ is described by
\begin{itemize}
    \item an open cover $X=\bigcup_i U_i$,
    \item a smooth manifold $N$ of dimension $\dim X-k$ and smooth submersions $\ga_i\colon U_i\to N$, and
    \item local diffeomorphisms $\pi_{ij}$ of transversals on overlaps such that $\pi_{ij}\circ\ga_i=\ga_j$ wherever both sides are defined.
\end{itemize}
\item The foliation is \emph{transversely holomorphic} if $N$ is a complex manifold and the changes of transverse coordinates $\pi_{ij}$ are holomorphic.
\end{enumerate}
\end{defn}	

In the transversely holomorphic case, we may identify each $U_i$ with an open subset of $\RR^k\times\CC^m$, where $m=(\dim_{\RR}X-k)/2$. We call such a chart a \emph{foliated coordinate chart}.

Let $\mathcal{G}$ be a foliation of dimension $k$ and real codimension $n$ on a manifold $M$. The foliation is \emph{Riemannian}
if $M$ admits a bundle-like Riemannian metric $g$. Equivalently, the
holonomy maps between local transversals are local isometries with respect
to a transverse Riemannian metric.

More explicitly, the metric induced by $g$ on the normal bundle
$Q=TM/T\mathcal{G}$ is invariant under holonomy. In a foliated chart with
transverse coordinates $(x^1,\ldots,x^n)$, this means that the transverse
part of the metric can be written as
$$
g_Q=\sum_{i,j=1}^{n} g_{ij}(x)\,dx^i\otimes dx^j,
$$
where the coefficients $g_{ij}$ depend only on the transverse coordinates.
A Riemannian metric with this property is called a \textit{bundle-like
metric}.
\subsection*{The K\"ahler cone and the Sasakian structure}

Let $(S,g)$ be a Riemannian manifold and define its cone by
\[
C(S)=(0,\infty)\times S,\qquad
\bar g=dr^2+r^2g,
\]
where $r$ is the radial coordinate and $\bar g$ is the cone metric. The
hypersurface $r=1$ is a copy of $S$, while the projection
$p\colon C(S)\to S$ forgets the radial coordinate. If the cone is K\"ahler, we call $(S,g)$ a \emph{Sasaki manifold}. Writing $\dim_{\mathbb C}C(S)=n+1$, we have $\dim_{\mathbb R}S=2n+1$.

Let $J$ denote the complex structure on the cone and $\bar\nabla$ its
Levi-Civita connection. The K\"ahler condition gives
\[
\bar\nabla J=0,
\]
and the K\"ahler form
\[
\Omega(U,V)=\bar g(JU,V)
\]
is parallel as well. The induced characteristic vector field on $S$ is
\[
\xi=\left.J(r\partial_r)\right|_{r=1}.
\]
Because $J(r\partial_r)$ is orthogonal to the radial direction, it is
tangent to the slice $r=1$. With the usual Sasakian normalization,
$\xi$ is the unit Reeb vector field. Its flow defines the Reeb foliation $\sF_\xi$.

For vector fields $X,Y$ on $S$, extend them to the cone so they are
independent of $r$. The cone connection satisfies
\[
\begin{aligned}
\bar\nabla_{r\partial_r}(r\partial_r)
    &=r\partial_r,\\
\bar\nabla_{r\partial_r}X
    =\bar\nabla_X(r\partial_r)
    &=X,\\
\bar\nabla_XY
    &=\nabla_XY-g(X,Y)\,r\partial_r,
\end{aligned}
\]
where $\nabla$ is the Levi-Civita connection of $g$.

The radial field $r\partial_r$ and its image $\xi=J(r\partial_r)$ preserve the cone complex structure, so
\[
\mathcal L_{r\partial_r}J=0,\qquad
\mathcal L_{\xi}J=0.
\]
For compact $S$, the closure of the Reeb flow in the isometry group is a torus $\mathbb T$. Its complexification $\mathbb T_{\CC}$ acts holomorphically on the cone. Let $\mathcal R(C(S))$ denote the coordinate ring of the affine cone (see Section~\ref{sec:blow up}). It has the weight decomposition
$$\mathcal{R}(C(S))=\bigoplus_{\al\in\sW}\mathcal R_\al,$$
where $\sW\subset\mathfrak t^*$ is the set of weights and $\mathcal R_\al$ is the weight space for the character $\chi_\al$. With our convention for the infinitesimal action,
$$\sL_\zeta f=\ii\al(\zeta)f,\qquad \zeta\in\mathfrak t,\quad f\in\mathcal R_\al.$$
The Sasaki cone in $\mathfrak t$ is
$$\mathfrak t^+=\{\zeta\in\mathfrak t : \al(\zeta)>0\text{ for every }\al\in\sW\setminus\{0\}\}.$$
Each element of $\mathfrak t^+$ determines a Reeb vector field. For the given Reeb field $\xi$, let $\eta=g(\xi,\cdot)$ be its dual one-form, and let $\sD=\ker\eta$ be the contact distribution. Then $TS=\sD\oplus L_\xi$, where $L_\xi$ is the line spanned by $\xi$. Define $\Phi$ on $TS$ by
$$\Phi|_{\sD}=J|_{\sD},\qquad \Phi|_{L_\xi}=0.$$
We can actually define the $\Phi$ intrinsically using $\nabla$, that is, $\Phi(X)=\nabla_X\xi$ and it also satisfies $\Phi^2=-\indicator+\xi\otimes\eta$. The transverse K\"ahler form $\omega$ is determined by
\[\label{def:tran metric}\omega(X,Y)=g(\Phi X,Y)=\tfrac12 d\eta(X,Y).\]
It is closed, and the Riemannian volume form is $dV_g=\omega^n\wedge\eta/n!$.
\begin{defn}
Let $M$ be a transversely complex manifold with foliation $\sG$, and let $V\subseteq M$ be a closed subset. We call $V$ a \emph{$\sG$-foliated subvariety}, or simply a \emph{foliated subvariety}, if every $p\in V$ has a foliated neighborhood $U_p$ with finitely many basic holomorphic functions $f_1,\ldots,f_r\in\mathcal O_{\sG}(U_p)$ such that $$
V\cap U_p= \{x\in U_p : f_1(x)=\cdots=f_r(x)=0\}
$$
and at every smooth point
$p\in V_{\mathrm{reg}}$,
$$
T_p\sG=T_p(\sG|_V)=T_pV\cap T_p\sG.
$$
\end{defn}
Equivalently, in the notation of Definition~\ref{foliation}, a foliated subvariety is locally the inverse image under $\ga_i$ of an analytic subset of $N$. Its \emph{transverse complex dimension} is the complex dimension of this transverse analytic subset.
\begin{defn}
	A $p$-form $\al$ on a foliated manifold $(M,\sG)$ is called a
	\textit{basic form} if
	$$
    \iota_v\alpha=0 \quad\text{and}\quad \sL_v\alpha=0 \qquad\text{for all }v\in\Gamma(T\sG).
	$$
\end{defn}
The transverse K\"ahler form $\omega$ in~\eqref{def:tran metric} is basic. More generally, a transversely holomorphic foliation has a holonomy-invariant complex structure on the normal bundle $TM/T\sG$. In a foliated chart, it is the pullback of the complex structure on the transverse coordinate domain.

Cartan's formula shows that the exterior derivative preserves basic forms. Let $\Omega_B^k(M,\RR)$ denote the space of real basic $k$-forms. Its cohomology is
$$
H^k_B(M,\RR):=
\frac{
\ker(d:\Omega^k_B(M,\RR)\to\Omega^{k+1}_B(M,\RR))
}{
\operatorname{im}(d:\Omega^{k-1}_B(M,\RR)\to\Omega^k_B(M,\RR))
}.
$$
The transverse complex structure gives a type decomposition
\[
  \Omega_B^r(M,\CC)
  =\bigoplus_{p+q=r}\Omega_B^{p,q}(M)
\]
and a decomposition
$$
  d_b=d|_{\Omega_B^r(M,\CC)}=\db+\dbarb,
$$
where the basic Dolbeault operators
$\db\colon\Omega_B^{p,q}(M)\to\Omega_B^{p+1,q}(M)$ and
$\dbarb\colon\Omega_B^{p,q}(M)\to\Omega_B^{p,q+1}(M)$ are given by
$$
\db\alpha := (d\alpha)^{p+1,q},
\qquad
\dbarb\alpha := (d\alpha)^{p,q+1}.
$$

We fix the normalization
\begin{equation}\label{eq:dc-convention}
  d_b^c:=\frac{\ii}{4\pi}(\dbarb-\db),
  \qquad
  d_bd_b^c=\nddbarb
\end{equation}
on basic forms.

\begin{defn}\label{tr kahler}
A transversely holomorphic foliated manifold $(M,\sG)$ is \emph{transversely K\"ahler} if it admits a smooth, closed, real basic $(1,1)$-form $\omega$ that is positive definite in the transverse directions. We call $\omega$ a \emph{transverse K\"ahler form}.
\end{defn}

\begin{defn}
Let $X$ be a compact manifold of real dimension $m+k$ with a $k$-dimensional foliation $\sG$. The foliation is \emph{homologically orientable} if $H_B^m(X,\RR)\ne 0$.
\end{defn}

On a compact Sasaki manifold, $[(d\eta)^n]_B\ne 0$, so the Reeb foliation is homologically orientable. On a compact homologically orientable transversely K\"ahler manifold, basic forms satisfy the $\db\dbarb$-lemma, the Lefschetz decomposition, and the Hodge theorem and the Hard - Lefschetz theorem. See~\cite{aziz,BG08,CDY,Masa,noz}.

\subsection{Currents and extension}
We recall the properties of basic currents used in the transverse analogues of the arguments in~\cite{DP}.

\begin{defn}
A current $T$ on $M$ is \emph{basic} if it is horizontal and invariant along the leaves, that is, if
$$
\iota_vT=0\qquad\text{and}\qquad \mathcal L_vT=0
\qquad\text{for all }v\in\Gamma(T\sG).
$$
Here contraction and the Lie derivative are defined by duality on compactly supported test forms.
\end{defn}
    In a foliated coordinate chart
    \((t^1,\ldots,t^k;x^1,\ldots,x^n)\), a basic current of degree \(p\)
    can be written locally as
    $$
    T=\sum_{i_1<\cdots<i_p}
    T_{i_1,\ldots,i_p}\, dx^{i_1}\wedge\cdots\wedge dx^{i_p},
$$
where the coefficients \(T_{i_1,\ldots,i_p}\) are distributions.
The basicness condition implies
$$
\frac{\partial T_{i_1,\ldots,i_p}}{\partial t^\alpha}=0,
\qquad 1\leq \alpha\leq k.
$$
Thus the coefficients depend only on the transverse coordinates.

\begin{defn}
Let $(M,\sG)$ be a compact homologically orientable transversely K\"ahler manifold. Fix a transverse K\"ahler form $\omega$, and let $\al$ be a smooth closed real basic $(1,1)$-form representing $[\al]\in H_B^{1,1}(M,\RR)$.
\begin{itemize}
	\item The class $[\alpha]$ is called \emph{transverse K\"ahler} if it admits a
	basic K\"ahler representative. Equivalently, there exists a smooth
	basic function $\varphi$ such that
	$$
	\alpha+\ddbarb\varphi>0
	$$
	on $M$.

	\item The class $[\alpha]$ is called \emph{transverse nef} if, for every
	$\varepsilon>0$, there exists a smooth basic function
	$\varphi_\varepsilon$ satisfying
	$$
    \alpha+\ddbarb\varphi_\varepsilon
	\geq -\varepsilon\omega
	$$
    on $M$.

	\item The class $[\alpha]$ is called \emph{transverse big} if it contains a
	basic K\"ahler current. That is, there exists a closed basic current
	$T\in[\alpha]$ such that
	$$
	T\geq\varepsilon\omega
	$$
	weakly as currents on $M$, for some $\varepsilon>0$.

	\item The class $[\alpha]$ is called \emph{transverse pseudoeffective} if it
	contains a closed, positive basic current.
\end{itemize}

\end{defn}

\begin{defn}
A subset $E\subset M$ is \emph{locally complete transversely pluripolar} if each $x_0\in M$ has a neighborhood $\Omega$ and a basic plurisubharmonic function $u\in L^1_{\mathrm{loc}}(\Omega)$ such that $E\cap\Omega=\{u=-\infty\}$. We use this local meaning below.
\end{defn}

\begin{defn}
A closed positive basic $(1,1)$-current $T$ on a transversely K\"ahler manifold $(M,\sG)$ has \emph{analytic singularities} if, near every point of $M$, it admits a local potential of the form $$
T = \ddbarb\varphi,
\qquad
\varphi = c\log\!\left(\sum_{j=1}^{N}|f_j|^{2}\right)+u,
$$
where $c>0$, the $f_j$ are basic holomorphic functions, and $u$ is basic and locally bounded.
\end{defn}
For a Riemannain foliation $(M,\sG)$ we can define a volume form on the leaf space $T\sG$ which makes it orientable. We call such a form $\sigma.$
Let $(M,\sG,\sigma)$ be a transverse holomorphic foliated manifold of complex dimension $n$ and $k$-dimensional leaves. Let $\sigma$ be the characteristic $k$-form with $d\sigma$ basic. A foliated subvariety $V$ of transverse codimension $p$ defines a closed positive basic integration current $[V]$ of bidegree $(p,p)$. On basic test forms it is represented by the pairing
$$\langle[V],\be\rangle=\int_{V_{\mathrm{reg}}}\be\wedge\sigma,
\qquad \be\in\Omega^{n-p,n-p}_{B,c}(M).$$
For a proper intersection of foliated analytic cycles, we use the integration current of the intersection cycle with its multiplicities. For two irreducible foliated subvarieties $V_1,V_2\subset M$ which intersects properly, we define the wedge of currents as follows: $$[V_1]\wedge[V_2]=[V_1\cap V_2].$$

The following compactness statement is proved in \cite{ZZ} and we state it without proof.
\begin{lem}[{\cite[Lemma 2.4]{ZZ}}]\label{lem:weak conv}
Let $M$ be compact and let $\mathcal G$ be a transversely holomorphic foliation of complex codimension $n$. Fix a transverse Hermitian form $\omega$ and a leafwise volume form $\sigma$. If $f$ is a positive continuous function on $M$, then the following set of positive basic currents of bidimension $(p,p)$
$$
\mathcal{T}
:=
\left\{
T\in\mathcal{D}_{p,p}^{\prime +}(M/\mathcal{G})
\;\middle|\;
\int_M f\,T\wedge \omega^p\wedge\sigma\leq 1
\right\}
$$
is weak-* compact and weak-* sequentially compact.
\end{lem}

The classical Skoda--El Mir theorem applies on each transverse coordinate domain. The resulting currents agree under the changes of transverse coordinates, which gives the following statement.
\begin{thm}\label{thm:Skoda ElMir}
Let $T$ be a closed positive basic current of bidimension $(p,p)$ on $X$, and let $E\subset X$ be a closed locally complete transversely pluripolar set. Then both $\indicator_ET$ and $\indicator_{X\setminus E}T$ are closed positive basic currents.
\end{thm}

\subsection{Blow-ups of Sasaki manifolds}\label{sec:blow up}
Let $Y=C(S)\cup\{y_0\}$ be the cone over a compact Sasaki manifold $(S,g,\xi)$ with its vertex $y_0$ adjoined. Let $\mathbb T$ be the closure of the Reeb flow in the isometry group of $S$. The torus acts holomorphically on $Y$ and transversely holomorphically on $S$. We use the equivariant affine model of the completed Sasaki cone, with the vertex at the origin and the torus acting diagonally on $\CC^N$. See the description in \cite{ACL}, and~\cite{CS18}. For $H^1(S,\RR)=0$, such a realization is also given in~\cite[Theorem~3.1]{craig}. Denote the projective closure of $Y$ by $\overline Y$.
    
Let $V\subset S$ be a closed foliated analytic subset. Invariance under the Reeb flow and closedness imply that $V$ is $\mathbb T$-invariant. Its cone $W=C(V)\cup\{y_0\}$ is also invariant. To see its algebraicity in the affine embedding, choose a rational Reeb vector in $\mathfrak t^+$. The associated $\CC^*$ acts with positive integral weights after rescaling. The punctured analytic cone $C(V)$ is invariant under this action, since it is complex analytic and $\mathbb T$-invariant. Its image in the weighted projective quotient is a closed analytic subset, as one sees in the local finite quotient charts. By Chow's theorem applied to a projective embedding of that quotient, the image is algebraic, and hence so is its affine cone $W$. Choose a $\mathbb T$-equivariant embedded resolution of the pair $(\overline Y,\overline W)$, denoted by $\pi\colon X\to\overline Y$, as in~\cite[Theorem 36]{koll}. Set $\widetilde Y=\pi^{-1}(Y)$ and let $\widetilde W$ denote the strict transform of $\overline W$ over $Y$.

Equivariance lifts the torus action to $\widetilde Y$. Away from $\pi^{-1}(y_0)$, the lifted fields $\xi$ and $-J\xi$ are nowhere zero, since they project to the corresponding nowhere-vanishing fields on $Y\setminus\{y_0\}$. Choose a $\mathbb T$-invariant K\"ahler form $\hat\chi$ on $X$ and write $h=\hat\chi(\cdot,J\cdot)|_{\widetilde Y}$.

The quotient $\widetilde S=(\widetilde Y\setminus\pi^{-1}(y_0))/\RR_+$ by the lifted radial flow identifies with $\pi^{-1}(S)$. Put $\widetilde V=\widetilde W\cap\widetilde S$. The map $\pi\colon\widetilde S\to S$ is transversely holomorphic and sends $\widetilde V$ onto $V$. Its restriction to $\widetilde V$ resolves $V$. The lifted Reeb field generates a foliation $\widetilde{\sF}_\xi$ on $\widetilde S$.

Let $\tilde\omega=\pi^*\omega$, and define a characteristic one-form by
$$\hat\eta=\frac{h(\xi,\cdot)}{h(\xi,\xi)}.$$
Then $\hat\eta(\xi)=1$ and $\mathcal L_\xi\hat\eta=0$, so $d\hat\eta$ is basic. The form $\hat\eta-\pi^*\eta$ is horizontal, hence its wedge product with $\tilde\omega^n$ vanishes. As $\pi$ has degree one, this gives
$$\int_{\tilde S}\tilde\omega^n\wedge\hat\eta=\int_S\omega^n\wedge\eta>0.$$
By Stokes' theorem, $[\tilde\omega^n]_B\ne0$, proving homological orientability; we collect these arguments and state them as a succeeding corollary, which was also proved in ~\cite[Theorem 4.1]{S}.

\begin{cor}\label{cor:h orientable}
The foliated manifold $(\tilde S,\tilde{\sF}_\xi)$ is transversely \"ahler and homologically orientable.
\end{cor}
An important point to note here is that the foliated submanifold of a homologically orientable transverse K\"ahler manifold is also a homologically orientable transverse K\"ahler manifold. We can just restrict all the structures from the ambient manifolds. We use these properties below when regularizing basic currents.
For the construction of transverse K\"ahler metric on $(\tilde{S},\sF_\xi,\hat{\eta})$, see \cite[Proposition 4.3]{B20}, also Theorem \ref{thm:bigness} at the end of this section.

\subsection{The basic Poincar\'e--Lelong formula and its applications}
We first recall the relevant bundle structures on foliated manifolds. For further details, see~\cite{BK}.
\begin{defn}\label{def:basic bundle}
Let $(M,\sF)$ be a foliated manifold. A \emph{basic vector bundle} of rank $r$ over $(M,\sF)$ is a smooth complex vector bundle $E$ equipped with an atlas of local trivializations over a foliated cover $M=\bigcup_\alpha U_\alpha$ such that each transition map
$$
f_{\alpha\beta}\colon U_\alpha\cap U_\beta\longrightarrow
\mathrm{GL}_r(\mathbb{C})
$$
is basic, meaning that it is constant on each plaque of the overlap.

If $(M,\sF)$ is transversely holomorphic, a \emph{basic holomorphic structure} on $E$ is given by such an atlas whose transition maps are transversely holomorphic.
\end{defn}

\begin{defn}\label{def:basic section}
Let $E \to M$ be a basic vector bundle of rank $r$. An $E$-valued differential form
$\nu\in\Omega^*(M;E)$ is \emph{basic} if in every local basic trivialization its coefficient forms are basic. Thus $\nu|_{U_\alpha}\in\Omega_B^*(U_\alpha)\otimes\CC^r$. In degree zero this defines a \emph{basic section}.
\end{defn}

\subsection*{The transverse Dolbeault operator}
	
	A basic holomorphic structure on $E$ induces an operator
	$$
	\dbar_{b,E}:\Omega_B^{p,q}(M;E)
	\longrightarrow\Omega_B^{p,q+1}(M;E).
	$$
    In a basic holomorphic frame, this operator applies $\dbarb$
	to each coefficient form. Equivalently, for a basic scalar
	form $\omega\in\Omega_B^{p,q}(M)$ and a basic section $s$,
	$$	\dbar_{b,E}(\omega\otimes s)
    =(\dbarb\omega)\otimes s
	+(-1)^{p+q}\omega\wedge\dbar_{b,E} s. $$
	It satisfies the integrability condition
	$$
	\dbar_{b,E}^{\,2}=0.
	$$
	
    Conversely, suppose that the exterior covariant derivative of a connection $\nabla$ on $E$ preserves local basic $E$-valued forms and decomposes on such forms as
	$$
	\left.\nabla\right|_{\Omega_B^*(M,E)}
	=\nabla'+\nabla'',
	$$
	with
	$$
    \nabla'\colon\Omega_B^{p,q}(M;E)\longrightarrow\Omega_B^{p+1,q}(M;E),
	\qquad
	\nabla'':
	\Omega_B^{p,q}(M;E)\longrightarrow\Omega_B^{p,q+1}(M;E).
	$$
    If $(\nabla'')^2=0$,
	then there is a unique basic holomorphic structure on \(E\),
	compatible with its given basic structure, for which
	$$
	\dbar_{b,E}=\nabla''.
	$$
This is the transverse analogue of the integrability criterion for holomorphic vector bundles~\cite{Kob}.
\subsection*{Flat partial connections}
	Let $E\to M$ be a smooth complex vector bundle over a
	foliated manifold $(M,\sF)$. A
	\emph{partial connection along }$\sF$ is a
	$\CC$-linear differential operator
	$$
	D:\Gamma(E)\longrightarrow
	\Gamma\bigl(E\otimes_{\CC}(T\sF_{\CC})^*\bigr)
	$$
	satisfying
	$$
	D_X(fs)=X(f)s+fD_Xs
	$$
	for every smooth complex-valued function $f$, every smooth
	section $s$, and every leafwise vector field $X$.
	
	Since $T\sF$ is involutive, the curvature of $D$ is defined by
	$$
	R^D(X,Y)s :=D_XD_Ys-D_YD_Xs-D_{[X,Y]}s,
	\qquad X,Y\in\Gamma(T\sF).
	$$
	The partial connection is \emph{flat} if \(R^D=0\).
	
	Equivalently, extend $D$ by the covariant exterior derivative
	to the spaces of leafwise forms
	$$
	\Omega_{\sF}^k(M;E)
	:=\Gamma\!\left(E\otimes_{\CC}\Lambda^k(T\sF_{\CC})^*	\right).
	$$
	Then flatness is the condition
	$$	
    D^2=0,	\qquad	D:\Omega_{\sF}^k(M;E)\longrightarrow \Omega_{\sF}^{k+1}(M;E).
	$$

	Suppose now that $E$ is equipped with a basic structure.
	There is a canonical partial connection
	$$
		D:\Gamma(E)\longrightarrow
		\Gamma\bigl(E\otimes_{\CC}(T\sF_{\CC})^*\bigr)
		\label{eq:canonical-partial-connection}
	$$
	defined, in a local basic frame \(e_1,\ldots,e_r\), by
	$$
	D_X\!\left(\sum_{j=1}^r f^j e_j\right)
	=\sum_{j=1}^r X(f^j)e_j.
	$$
	This formula is independent of the basic frame, since the
	transition matrices are constant in leafwise directions.
	In particular, for a basic section $s$ and an arbitrary
	smooth function $f$,
	$$
	D_X(fs)=X(f)s.
	$$
	Thus a section $s\in\Ga(E)$ is basic if and only if $Ds=0$.

	In basic frames, \(D\) acts by ordinary differentiation along
	the leaves. Its extension to leafwise forms therefore
	satisfies \(D^2=0\). Thus the canonical partial connection
	is flat.

Conversely, let \(D\) be a flat partial \(\sF\)-connection on
	\(E\). By Rawnsley's local trivialization
	theorem~\cite{Rawn}, there are local frames consisting
	of sections \(s\) satisfying \(Ds=0\).
	
	The transition functions between these frames are basic,
	so these frames determine a basic vector bundle structure
	on \(E\). Consequently, basic vector bundle structures on
	\(E\) correspond to flat partial \(\sF\)-connections on \(E\).
\begin{defn}
An ordinary connection $\nabla\colon\Gamma(E)\to\Omega^1(M;E)$ is a \emph{basic connection} if its exterior covariant derivative preserves local basic $E$-valued forms. Explicitly, for every open set $U\subset M$ and every $k\geq 0$,
	$$
	\nabla\bigl(\Omega_B^k(U;E)\bigr)
	\subset\Omega_B^{k+1}(U;E).
	$$
\end{defn}
    On basic forms, the Leibniz rule becomes
	$$
	\nabla(\omega\wedge u)
	=d_b\omega\wedge u+(-1)^k\omega\wedge\nabla u,
	\qquad \omega\in\Omega_B^k(M).
	$$
In each local basic frame, the connection matrix consists of basic one-forms. In particular, the restriction of $\nabla$ to $T\sF$ is the canonical flat partial connection.
\begin{defn}
    A Hermitian metric $h$ on $E$ is \emph{basic} if its matrix
	in basic frames has basic entries. Equivalently, $D$
    preserves $h$, meaning that for every real leafwise vector field $X$ and smooth sections $s_1,s_2$,
	$$
	X\bigl(h(s_1,s_2)\bigr)
	=h(D_Xs_1,s_2)+h(s_1,D_Xs_2).
	$$
\end{defn}

    Suppose that $E$ admits a basic connection $\nabla$.
	Its curvature is a basic $\text{End}(E)$-valued two-form,
	$$
	R^\nabla:=\nabla^2
	\in\Omega_B^2(M;\text{End}(E)).
	$$
	
	Define the \emph{basic Chern forms}
	$$
	c_k(E,\nabla)\in\Omega_B^{2k}(M),
	\qquad 1\leq k\leq r,
	$$
	by the identity
	$$
	\det\!\left(I-\frac{R^\nabla}{2\pi i}\right)
	=1+\sum_{k=1}^r c_k(E,\nabla),
	$$
	where $c_k(E,\nabla)$ is the component of differential-form
	degree $2k$, and products of differential forms are
	wedge products.

    As in ordinary Chern--Weil theory, each $c_k(E,\nabla)$
	is closed, and its class in basic cohomology is independent
	of the choice of basic connection for the fixed basic
	structure on $E$.
	
	The \emph{\(k\)-th basic Chern class} is therefore
	$$
	c_{k,B}(E):=[c_k(E,\nabla)]_B
	\in H_B^{2k}(M,\CC).
	$$
\begin{rem}
A bundle admitting a basic connection need not admit a basic Hermitian metric. If $E$ admits a basic Hermitian metric and a compatible basic connection, the classes $c_{k,B}(E)$ are independent of both choices.
\end{rem}

The following example specializes~\cite[Example 3.7]{BK} to a unitary connection.
\begin{ex}\label{ex:line}
Let $(S,\sF_\xi,\xi,\eta,g)$ be a Sasaki manifold, let $\omega=\tfrac12d\eta$, and fix $\lambda\in\RR$. Equip the smooth trivial line bundle $L_\lambda=S\times\CC$ with its constant Hermitian metric $h$ and unit frame $e$. The unitary connection
$$\nabla^\lambda=d-\ii\lambda\eta$$
has curvature $R^{\nabla^\lambda}=-\,\ii\lambda\,d\eta$ of basic type $(1,1)$. Its restriction to the Reeb direction defines the leafwise flat connection
$$D^\lambda_\xi(fe)=(\xi(f)-\ii\lambda f)e.$$
The vanishing of the $(0,2)$ curvature and of $\iota_\xi R^{\nabla^\lambda}$ gives the induced basic holomorphic structure. With the normalization~\eqref{eq:dc-convention}, its first Chern form is
$$c_{1,B}(L_\lambda,h)=\frac{\ii}{2\pi}R^{\nabla^\lambda}
=\frac{\lambda}{2\pi}d\eta=\frac{\lambda}{\pi}\omega.$$
\end{ex}
Homogeneous holomorphic functions on the cone give basic holomorphic sections of these line bundles. Their zeros will supply the divisors used below.
\begin{lem}\label{lem:cone-function}
Let $F\in\sO(C(S))$ be homogeneous of real weight $\lambda$, so that $\sL_{r\partial_r}F=\lambda F$. Then $\sL_\xi F=\ii\lambda F$.
    Consequently, the cone hypersurface $D_F:=\{F=0\}$ is invariant under both
    radial dilations and the Reeb flow, and
    $$  H_F:=D_F\cap\{r=1\}=D_F\cap S    $$
is a foliated analytic hypersurface of $S$ whenever $F$ is nonzero and $H_F$ is nonempty.
\end{lem}

\begin{proof}
Since $dF$ is complex linear and $\xi=J(r\partial_r)$ on the cone,
$$\sL_\xi F=dF(Jr\partial_r)=\ii\,dF(r\partial_r)=\ii\lambda F.$$
If $\varphi_t$ is the Reeb flow, integration gives $F\circ\varphi_t=e^{\ii\lambda t}F$. Radial homogeneity likewise gives $F(\rho r,x)=\rho^\lambda F(r,x)$ for $\rho>0$. The zero set is therefore invariant under both flows. Locally their generators span a holomorphic one-dimensional foliation of the cone. In a holomorphic flow box its invariant hypersurface is the inverse image of an analytic hypersurface on a transversal. Restricting to the link gives the assertion.
\end{proof} 
In the frame $e$ of Example~\ref{ex:line}, the section $s=(F|_S)e$ satisfies $D^\lambda_\xi s=0$. It is transversely holomorphic since $F$ is holomorphic and $\eta$ vanishes on the horizontal $(0,1)$ directions. The next proposition identifies the basic class of its divisor.

\begin{prop}\label{prop:basic-PL}
Let $(L,h)$ be a basic Hermitian holomorphic line bundle and let $s$ be a
nonzero basic holomorphic section. As basic currents of type $(1,1)$ we have
\begin{equation}\label{eq:basic-PL}
  [\Div(s)]
  =c_{1,B}(L,h)+\nddbarb\log|s|_h^2.
\end{equation}
In particular,
$$
  [[\Div(s)]]_B=c_{1,B}(L)
$$
in basic cohomology. If $s$ is a nonzero basic holomorphic section of $L^m$, then
\begin{equation}\label{eq:basic-PL-power}
  [\Div(s)]
  =m\,c_{1,B}(L,h)+\nddbarb\log|s|_{h^m}^2,
\end{equation}
and hence
$$
  [[\Div(s)]]_B=m\,c_{1,B}(L).
$$
\end{prop}

\begin{proof}
Choose a foliated chart $U$ and a nowhere-vanishing basic holomorphic frame
$e$ of $L$ over $U$.  Write $s=fe$ and $h_e=|e|_h^2$.  Then
\begin{equation}\label{eq:norm-factorization}
  |s|_h^2=|f|^2h_e.
\end{equation}
The function $\log|f|^2$ is locally integrable. Taking logarithms in~\eqref{eq:norm-factorization} and applying $d_bd_b^c=\nddbarb$ in the sense of distributions gives
\begin{align*}
  d_bd_b^c\log|s|_h^2
  &=\nddbarb\log|f|^2
    +\nddbarb\log h_e.
\end{align*}
On each transverse slice, the ordinary Poincaré--Lelong formula gives
$$
  \nddbarb\log|f|^2
  =[\Div(f)].
$$
Because the changes of transverse coordinates and local frames preserve
both sides, these local identities glue to a global identity of basic
currents. The basic first Chern form satisfies
$$
  \nddbarb\log h_e
  =-c_{1,B}(L,h).
$$
Moreover, $\Div(f)$ is precisely the local expression for $\Div(s)$.
Therefore
$$
  d_bd_b^c\log|s|_h^2
  =[\Div(s)]-c_{1,B}(L,h),
$$
which gives~\eqref{eq:basic-PL}. The $d_b$-exact term vanishes in basic cohomology.

Applying the same identity to $(L^m,h^m)$ and using $c_{1,B}(L^m,h^m)=m\,c_{1,B}(L,h)$ gives~\eqref{eq:basic-PL-power} and its cohomological consequence.
\end{proof}

\begin{prop}\label{prop:one-divisor}
Let $(M,\sF,\xi)$ be a homologically orientable transversely K\"ahler manifold with one-dimensional foliation generated by $\xi$. Choose a one-form $\eta$ with $\eta(\xi)=1$ and $\iota_\xi d\eta=0$. Let $Z\subset M$ be a compact foliated complex submanifold of transverse complex dimension $q$. Let $(L,h)$ be a basic Hermitian holomorphic line bundle and put
$$
  \omega=c_{1,B}(L,h).
$$
Let $s\in H_B^0(M,L^m)$ be a basic holomorphic section whose divisor
$H=\Div(s)$ does not contain any component of $Z$ and intersects $Z$
properly.  If $\gamma$ is a smooth closed basic form of transverse degree
$2q-2$, then
$$
  \int_{Z\cap H}\gamma\wedge\eta
  =m\int_Z\gamma\wedge\omega\wedge\eta.
$$
The intersection on the left is counted with the vanishing multiplicities
of $s|_Z$.
\end{prop}

\begin{proof}
Proper intersection implies that $s|_Z$ is nonzero on each component and that its divisor is the intersection cycle $Z\cdot H$. Proposition~\ref{prop:basic-PL} on $Z$ therefore gives
\begin{equation}\label{eq:restriction-PL}
  [Z\cap H]
  =m\,\omega|_Z+d_bd_b^c u,
  \qquad
  u:=\log|s|_{h^m}^2\big|_Z.
\end{equation}
Pairing this identity with $\gamma\wedge\eta$ gives
\begin{align}
  \int_{Z\cap H}\gamma\wedge\eta
  &=m\int_Z\gamma\wedge\omega\wedge\eta
    +\int_Z\gamma\wedge d_bd_b^c u\wedge\eta.
  \label{eq:paired-PL}
\end{align}
To see that the last term vanishes, take $u_\varepsilon=\log(|s|_{h^m}^2|_Z+\varepsilon)$. This is a globally defined smooth basic function. The basic form $\theta_\varepsilon=\gamma\wedge d_b^cu_\varepsilon$ has transverse degree $2q-1$, so $\theta_\varepsilon\wedge d\eta=0$ on $Z$ by degree. Since $d_b\gamma=0$, Stokes' theorem gives
$$\int_Z\gamma\wedge d_bd_b^cu_\varepsilon\wedge\eta
=\int_Z d(\theta_\varepsilon\wedge\eta)=0.$$
As $\varepsilon\downarrow0$, $u_\varepsilon\to u$ in $L^1_{\mathrm{loc}}$, so $d_bd_b^c u_\varepsilon\to d_bd_b^c u$ as currents. Passing to the limit in the preceding identity proves the assertion by~\eqref{eq:paired-PL}.
\end{proof}

\begin{rem}\label{rem:singular-cycles}
For cycles, the integral is extended by linearity with respect to the multiplicities of the irreducible components. The following theorem treats a possibly singular irreducible component.
\end{rem}

We now obtain the divisor intersection formula for compact foliated subvarieties of a Sasaki manifold.

\begin{thm}\label{thm:one-divisor}
Let $(S,\sF,\eta)$ be a Sasaki manifold and let $Z\subset S$ be a compact foliated subvariety of pure transverse complex dimension $q$. Let $(L,h)$ be a basic Hermitian holomorphic line bundle and put
\[
  \omega=c_{1,B}(L,h).
\]
Let $s\in H_B^0(S,L^m)$ be a basic holomorphic section whose divisor
$H=\Div(s)$ does not contain any component of $Z$ and intersects $Z$
properly.  If $\gamma$ is a smooth closed basic form of transverse degree
$2q-2$, then
\begin{equation}\label{eq:one-divisor}
  \int_{Z\cap H}\gamma\wedge\eta
  =m\int_Z\gamma\wedge\omega\wedge\eta.
\end{equation}
The intersection on the left is counted with the vanishing multiplicities
of $s|_Z$.
\end{thm}
\begin{proof}
By linearity, it suffices to treat irreducible $Z$. The smooth case is Proposition~\ref{prop:one-divisor}. In general, take an equivariant embedded resolution of its cone as in Section~\ref{sec:blow up}. Denote the induced smooth strict transform by $\widetilde Z$ and the resulting proper modification by $\mu\colon\widetilde Z\to Z$. The lifted Reeb field admits the characteristic form $\hat\eta$ constructed there.

Apply Proposition~\ref{prop:one-divisor} on $\widetilde Z$ to the pullback bundle and section, with $\widetilde\gamma=\mu^*\gamma$ and $\widetilde\omega=\mu^*\omega$. Since $\hat\eta-\mu^*\eta$ is horizontal, its wedge product with a basic form of top transverse degree vanishes, both on $\widetilde Z$ and on the regular part of each divisor. We may therefore replace $\hat\eta$ by $\mu^*\eta$ in both integrals. Thus,
$$\int_{Z\cap H}\ga\wedge\eta=\int_{\tilde{Z}\cap\pi^{-1}(H)}\tilde{\ga}\wedge\hat{\eta}=m\int_{\tilde{Z}}\tilde{\ga}\wedge\tilde{\omega}\wedge\hat{\eta}=m\int_{Z}\ga\wedge\omega\wedge\eta.$$
The proper pushforward identities $\mu_*[\widetilde Z]=[Z]$ and $\mu_*[\Div(\mu^*s)]=[Z\cdot H]$ now yield~\eqref{eq:one-divisor}. The latter identity is the projection formula for a Cartier divisor on each transverse chart, including intersection multiplicities.
\end{proof}

The next theorem is in the same spirit of transverse K\"ahler metric construction on the blow-up of the cone obtained in \cite[Proposition 4.3]{B20}. But we further prove that this blow-up also pulls back the transverse big classes to transverse big classes.

\begin{thm}\label{thm:bigness}
    Let $\pi:(\widetilde S,\widetilde{\mathcal F}_\xi,\hat{\eta})\to(S,\mathcal F_\xi,\eta)$ be a
composition of equivariant transverse blow-ups along smooth foliated centers in a compact Sasaki manifold and let $\omega=\tfrac12 d\eta$. Then there exist a transverse K\"ahler form $\widehat\omega$ on $\widetilde S$ and a basic function $\rho$ with logarithmic poles along the exceptional divisors such that
\[
   \pi^*\omega+d_b d_b^c\rho\ \ge\ \widehat\omega .
\]
Consequently, if $[\alpha]$ is transverse big on $S$, then
$\pi^*[\alpha]$ is transverse big on $\widetilde S$.
\end{thm}
\begin{proof}
    Let us first assume that, $\pi$ is a blow-up of one irreducible foliated subvariety which resolves its singularity and we denote the exceptional divisor by $E$.

    Then $E$ has local basic holomorphic defining
functions $f_i$. On overlaps, $g_{ij}=f_i/f_j$ is nowhere vanishing
and basic holomorphic. Hence the frames
$$
e_i=g_{ij}^{-1}e_j
$$
define a basic holomorphic structure on $\sO_{\tilde{\sF}_\xi}(E)$.
Its canonical section is $s_E|_{U_i}=f_i e_i$. For the canonical
flat partial connection $D$, we have
$$
D_{\xi}s_E=\xi(f_i)e_i=0,
\qquad
\dbar_{b,\sO_{\tilde{\sF}_\xi}(E)}s_E=(\dbarb f_i)e_i=0.
$$
Thus $s_E$ is a basic holomorphic section with
$\operatorname{Div}(s_E)=E$.
     
     Choose a hermitian metric $h$ on $\mathcal O_{\tilde{\sF}_\xi}(E)$ whose dual restricts to the Fubini--Study metric on $\mathcal O_{\tilde{\sF}_\xi}(-E)|_E=\mathcal O_{\mathbb P(N)}(1)$, where $N$ is the transverse normal bundle of the center. Use an invariant metric on $N$, extend the induced
metric from $E$, and average the extension over the lifted torus action on the line bundle. The Reeb lift fixes the canonical section, so the invariant metric is basic. Thus
$-c_{1,B}(\mathcal O_{\tilde{\sF}_\xi}(E),h)>0$ on $\ker d\pi$ in transverse directions.
By compactness, for sufficiently small $t>0$,
$$
 \widehat\omega=\pi^*\omega-t\,c_{1,B}(\mathcal O_{\tilde{\sF}_\xi}(E),h)>0,\qquad
 \rho=t\log|s_E|_h^2,\qquad
 \pi^*\omega+d_b d_b^c\rho=\widehat\omega+t[E].
$$
Here $s_E$ is the canonical section and the last identity is basic Poincar\'e--Lelong formula, that is Proposition \ref{prop:basic-PL}. Now, if $\pi$ is a sequence of blow-ups resolving singularities at smooth centres, then iterate, pulling back each logarithmic term to the final blow-up and summing them to obtain $\rho$.
If $T\in[\alpha]$ satisfies $T\ge\delta\omega$, its pullback is defined by local potentials on transverse charts. Hence
$$
 \pi^*T+\delta d_b d_b^c\rho
 \ \in\ \pi^*[\alpha],\qquad
 \pi^*T+\delta d_b d_b^c\rho\ \ge\ \delta\widehat\omega .
$$
\end{proof}

\section{Concentration of mass}
\subsection{Transverse K\"ahler metrics and prescribed singularities}
Let $\mathbb T\subset\operatorname{Aut}(M,g)$ be the torus generated by the leafwise flows in our standing assumptions. Write $\vartheta$ for its Haar probability measure. The torus acts by transverse holomorphic isometries and preserves $\omega$, $\Phi$, and the transverse $(1,0)$-bundle.

\begin{lem}\label{lem:regularization lemma}
Let $(M,\sG,\sigma)$ be a compact, homologically orientable, transversely K\"ahler manifold of transverse complex dimension $n$. Fix a transverse K\"ahler form $\omega$ and a proper foliated analytic subset $V\subset M$. There exist basic quasi-plurisubharmonic functions $\psi$ and $\psi_\vep$, $0<\vep\leq1$, with the following properties.
\begin{enumerate}[(i)]
\item\label{lem:reg 1} The function $\psi$ is smooth on $M\smallsetminus V$ and satisfies $\ddbarb\psi\geq-A\omega$ for some $A>0$. It has logarithmic singularities along $V$. More precisely, for local basic holomorphic generators $g_k$ of the ideal of $V$,
$$
\psi=\tfrac12\log\sum_k|g_k|^2+O(1).
$$
\item\label{lem:reg 2} The functions $\psi_\vep$ are smooth on $M$, decrease to $\psi$ as $\vep\downarrow0$, and satisfy $\ddbarb\psi_\vep\geq-A\omega$.
\item\label{lem:reg 3} Set
$$
\omega_\vep=\omega+\tfrac{1}{2A}\ddbarb\psi_\vep\geq\tfrac12\omega,
\qquad V_\vep=\{x\in M:\psi(x)<\log\vep\}.
$$
For each $x\in V$ and each foliated neighborhood $U$ of $x$, there is a constant $\delta(U)>0$, independent of $\vep$, such that
$$
\int_{U\cap V_\vep}\omega_\vep^n\wedge\sigma\geq\delta(U).
$$
\item\label{lem:reg 4} For $0\leq p\leq n$, the positive currents $\omega_\vep^p$ have uniformly bounded mass. If $V'$ is an irreducible component of $V$ of transverse codimension $p$, then every neighborhood $U$ of a regular point of $V'$ satisfies
$$
\int_{U\cap V_\vep}\omega_\vep^p\wedge\omega^{n-p}\wedge\sigma\geq\delta_p(U)>0,
$$
with $\delta_p(U)$ independent of $\vep$. In particular, any weak limit $\Theta$ of $\omega_\vep^p$ as $\vep\downarrow0$ satisfies $\Theta\geq\delta'[V']$ for some $\delta'>0$.
\end{enumerate}
\end{lem}
\begin{proof}
Choose a finite cover of $M$ by foliated charts $B_i=U_i\times(-\delta_i,\delta_i)^k\subset\CC^n\times\RR^k$ such that the basic ideal $\sJ_{V,\sG}$ has basic holomorphic generators $G_i=(g_{i,1},\ldots,g_{i,m_i})$ on a neighborhood of $\overline{B_i}$. Choose smooth real cutoffs $\theta_i$ with support in $B_i$ and $\sum_i\theta_i^2=1$. Put
\[
F(x)=\sum_i\theta_i(x)^2|G_i(x)|^2,\qquad
h=\tfrac12\log F,\qquad h_\vep=\tfrac12\log(F+\vep^2).
\]
Define the basic potentials by averaging over $\mathbb T$,
$$
\psi(x)=\int_{\mathbb T}h(t\cdot x)\,d\vartheta(t),\qquad
\psi_\vep(x)=\int_{\mathbb T}h_\vep(t\cdot x)\,d\vartheta(t).
$$

We first compare $F(t\cdot x)$ with $F(x)$. Locally $F$ is comparable to the squared norm of any system of generators. Indeed, at least one cutoff is bounded below on a neighborhood of each point, and on smaller neighborhoods the holomorphic matrices relating two systems of generators are bounded. For each fixed $t$, the identity $t^*\sJ_{V,\sG}=\sJ_{V,\sG}$ and compactness therefore give a two-sided comparison with a constant depending on $t$. To make the comparison uniform, put
$$
A_m=\{t\in\mathbb T:m^{-1}F(x)\leq F(t\cdot x)\leq m F(x)
\text{ for all }x\in M\},\qquad m=1,2,\ldots.
$$
These closed, symmetric sets cover $\mathbb T$ and satisfy $A_m A_k\subseteq A_{mk}$. By the Baire category theorem, some $A_m$ contains a nonempty open set $O$. For $t_0\in O$, the identity neighborhood $t_0^{-1}O$ lies in $A_{m^2}$. Finitely many translates of this neighborhood cover the compact torus. Each translating element lies in some $A_k$, so $\mathbb T=A_K$ for a sufficiently large $K$. Hence $|\psi-h|\leq\frac12\log K$ off $V$. This proves the asserted logarithmic behavior. The averages are smooth off $V$, and monotone convergence gives $\psi_\vep\downarrow\psi$.

The cutoffs can vary along the leaves. To differentiate before averaging, let $H=(T\mathcal G)^\perp$ for the invariant bundle-like metric. Extend horizontal forms by zero on $T\mathcal G$ and write $\partial_H,\bar\partial_H$ for the corresponding type components of exterior differentiation followed by horizontal projection. On smooth real functions define
$$
 D_H f=\tfrac{\ii}{2}(\partial_H\bar\partial_H f-\bar\partial_H\partial_H f).
$$
This real horizontal $(1,1)$-form equals $\ddbarb f$ when $f$ is basic. The invariant splitting and transverse complex structure give $D_H(t^*f)=t^*D_H f$. The projected first derivatives obey the product rule on horizontal forms. In particular, for smooth real $u$ and $b$,
$$D_H b(u)=b'(u)D_Hu+\ii b''(u)\,\partial_Hu\wedge\bar\partial_Hu.$$
For a basic holomorphic generator $g$, $\bar\partial_Hg=0$ and $D_Hg=0$. These rules give the following identities.
\begin{align*}
\bar\partial_H h_\vep
&=\frac12\frac{\sum_{i,k}\theta_i g_{i,k}\overline{\ga_{i,k}}}{F+\vep^2},
\qquad \ga_{i,k}=\theta_i\partial_H g_{i,k}+2g_{i,k}\partial_H\theta_i,\\
D_H h_\vep
&=\frac{\ii}{2}\left(\frac{\sum_{i,k}\ga_{i,k}\wedge\overline{\ga_{i,k}}}{F+\vep^2}
-\frac{\bigl(\sum_{i,k}\theta_i\overline{g_{i,k}}\ga_{i,k}\bigr)
\wedge\bigl(\sum_{i,k}\theta_i g_{i,k}\overline{\ga_{i,k}}\bigr)}{(F+\vep^2)^2}\right)\\
&\quad+\frac{\sum_{i,k}|g_{i,k}|^2
(\theta_i D_H\theta_i-\ii\partial_H\theta_i\wedge\bar\partial_H\theta_i)}{F+\vep^2}.
\end{align*}
For a transverse $(1,0)$-vector $v$, Cauchy--Schwarz gives
\[\label{ineq:form minimax}
\frac12\left(\frac{\sum_{i,k}|\ga_{i,k}(v)|^2}{F+\vep^2}
-\frac{\bigl|\sum_{i,k}\theta_i\overline{g_{i,k}}\ga_{i,k}(v)\bigr|^2}{(F+\vep^2)^2}\right)
\\ \geq\frac{\vep^2}{2(F+\vep^2)^2}\sum_{i,k}|\ga_{i,k}(v)|^2 .
\]
On the supports of the cutoff derivatives, $|g_{i,k}|^2\leq C F$ by local comparison of generators. Thus the cutoff term is bounded below by $-A\omega$, uniformly in $\vep$. In particular,
$$
\omega_{h_\vep}:=\omega+\tfrac{1}{2A}D_H h_\vep\geq\tfrac12\omega.
$$
Averaging and using the invariance of $\omega$ gives
$$
\omega_\vep=\int_{\mathbb T}t^*\omega_{h_\vep}\,d\vartheta(t)
=\omega+\tfrac{1}{2A}\ddbarb\psi_\vep\geq\tfrac12\omega.
$$
This proves the curvature bounds in \eqref{lem:reg 1} and \eqref{lem:reg 2}, the first by passage to the limit.

Fix a regular point of $V$ where its transverse codimension is $p$. Choose transverse holomorphic coordinates $z=(z',z'')$, with $z'=(z^1,\ldots,z^p)$, such that $V=\{z'=0\}$ locally. Let $\Nu$ be the subbundle spanned by the first $p$ transverse coordinate vectors. At the chosen point $\gamma_{j,k}=\theta_j\db g_{j,k}$. Their restrictions to $\Nu$ have rank $p$, and retain this rank on a smaller chart.

We apply the equivariant Hessian estimate on a shrinking tube. By continuity, after shrinking the chart there are a neighborhood $O$ of the identity in $\mathbb T$ and $b>0$ such that
$$\sum_{j,k}\big|\gamma_{j,k}(dt_x v)\big|^2\geq b|v|_\omega^2
\quad(t\in O,\ v\in\Nu_x),$$
where the forms on the left are evaluated at $t\cdot x$. Indeed, the rank bound holds at the center for $t=1$ and persists uniformly on the unit sphere of the normal plane. Take fixed compact tangential and leafwise patches of positive volume. On their product with $|z'|\leq a\vep$, one has $F(t\cdot x)\leq K F(x)\leq C a^2\vep^2$. For $a>0$ sufficiently small this tube is contained in $V_\vep$, by the comparison of $\psi$ with $h$.

Now \eqref{ineq:form minimax} bounds the positive square term of $t^*\omega_{h_\vep}$ from below by $b'\vep^{-2}$ on the same $p$-plane $\Nu_x$ for every $t\in O$. The cutoff error is absorbed into the background form. All the remaining translates are bounded below by $\omega/2$. Since $\vartheta(O)>0$, averaging preserves a lower bound $b''\vep^{-2}$ on $\Nu_x$. By the min--max principle, at least $p$ eigenvalues of $\omega_\vep$ relative to $\omega$ are at least $b''\vep^{-2}$, while all eigenvalues are at least $1/2$. Therefore on the tube
\[
 \omega_\vep^p\wedge\omega^{n-p}\ge c\vep^{-2p}\omega^n .
\]
The normal volume is comparable to $\vep^{2p}$. Integrating gives the required uniform positive lower bound over $U\cap V_\vep$. Since $\omega_\vep^n\geq2^{-(n-p)}\omega_\vep^p\wedge\omega^{n-p}$, this also proves the top-degree bound. Every neighborhood of a singular point contains a regular patch, which gives \eqref{lem:reg 3} there as well.

Finally, $[\omega_\vep]=[\omega]$ gives the mass identity
$$
\int_M\omega_\vep^p\wedge\omega^{n-p}\wedge\sigma
=\int_M\omega^n\wedge\sigma.
$$
Let $\Theta$ be a subsequential weak limit of $\omega_\vep^p$, as in Lemma~\ref{lem:weak conv}. Choose the preceding compact tubes around a regular patch of $V'$ disjoint from the other components. Their uniform mass lower bound passes to every closed neighborhood of the limiting compact patch, and then to the patch itself by continuity from above. Hence $\Theta$ has positive mass on $V'$. Theorem~\ref{thm:Skoda ElMir} and the support theorem on transverse charts give $\indicator_{V'}\Theta=\lambda[V']$ for some $\lambda>0$. Thus $\Theta\geq\lambda[V']$, proving \eqref{lem:reg 4}.
\end{proof}

\subsection{Mass concentration}
    To construct a K\"ahler current in a nef class with positive volume, Demailly and P\u{a}un~\cite{DP} use a mass concentration technique for the Monge--Amp\`ere equation on the product manifold. By concentrating mass along the diagonal, they obtain a positive current $\Theta$ dominating the integration current of the diagonal. The desired K\"ahler current is then obtained by wedging $\Theta$ with the pullback of a K\"ahler form from the second factor and pushing it forward to the original manifold. In our transverse setting, however, the diagonal is invariant under the diagonal torus action, but not under the full product torus action. This makes their construction less suitable for our approach.  Instead, we combine the mass concentration argument with the basic Poincar\'e--Lelong formula to construct the required transverse K\"ahler current (cf.~\cite[Lemma 4.3]{VV}).

\begin{prop}\label{appl. of approx}
Let $(M,\sG,\sigma)$ be a compact, homologically orientable, transversely K\"ahler manifold, and let $\omega$ be a transverse K\"ahler form. Suppose that $[\al]\in H_B^{1,1}(M,\RR)$ is nef and $\int_M\al^n\wedge\sigma>0$. For every foliated analytic subvariety $V\subset M$ of pure transverse codimension $p$, there is a closed positive basic $(p,p)$-current $\Theta\in[\al]^p$ such that $\Theta\geq\delta_V[V]$ for some $\delta_V>0$.
\end{prop}
\begin{proof}
Let $\omega_\vep$ be the family associated with $V$ in Lemma~\ref{lem:regularization lemma}. Since $[\al]$ is nef, $[\al+\vep\omega]$ is transversely K\"ahler for each $\vep>0$. The transverse Calabi--Yau theorem~\cite{aziz,FZ} yields a transverse K\"ahler representative $\al_\vep=\al+\vep\omega+\ddbarb\vp_\vep$ satisfying
\[\label{tyau} \al_\vep^n=C_\vep\omega_\vep^n,\]
where
$$
C_\vep=\frac{\int_M(\al+\vep\omega)^n\wedge\sigma}
{\int_M\omega^n\wedge\sigma}
\geq C_0:=\frac{\int_M\al^n\wedge\sigma}{\int_M\omega^n\wedge\sigma}>0.
$$
The inequality follows from the nonnegativity of the mixed intersections of the nef class $[\al]$ with $[\omega]$.
At $x\in M$, denote the eigenvalues of $\al_\vep$ relative to $\omega_\vep$ by
\[\label{eig in} \la_1(x)\leq\cdots\leq\la_n(x).\]
Equation~\eqref{tyau} gives
\[\label{neie} \la_1(x)\cdots\la_n(x)=C_\vep.\]
Fix a regular point of $V$ and a neighborhood $U$ of that point. Lemma~\ref{lem:regularization lemma} gives
\[\label{conmas} \int_{U\cap V_\vep}\omega_\vep^p\wedge\omega^{n-p}\wedge\sigma\geq\delta_p(U)>0.\]
By \eqref{eig in},
\[\label{pein} \al_\vep^p\geq\la_1\cdots\la_p\,\omega_\vep^p,\]
\[\label{n-pein} \al_\vep^{n-p}\wedge\omega_\vep^p\geq\frac1{n!}\la_{p+1}\cdots\la_n\,\omega_\vep^n.\]
Set $L=\la_{p+1}\cdots\la_n$ (with the empty product equal to $1$). The last inequality gives
$$
\int_M L\omega_\vep^n\wedge\sigma
\leq n!\int_M(\al+\vep\omega)^{n-p}\wedge\omega^p\wedge\sigma\leq N,
$$
where $N$ is independent of $0<\vep\leq1$. For $\delta>0$ put $E_\delta=\{L>N/\delta\}$. Then $\int_{E_\delta}\omega_\vep^n\wedge\sigma\leq\delta$. Since $\omega_\vep\geq\omega/2$,
\[\label{cmas}
\int_{E_\delta}\omega_\vep^p\wedge\omega^{n-p}\wedge\sigma\leq 2^{n-p}\delta.
\]
By \eqref{conmas} and \eqref{cmas}, the $\omega_\vep^p\wedge\omega^{n-p}\wedge\sigma$-mass of $(U\cap V_\vep)\smallsetminus E_\delta$ is at least $\delta_p(U)-2^{n-p}\delta$. On that set, \eqref{neie} and \eqref{pein} give $\al_\vep^p\geq(C_\vep\delta/N)\omega_\vep^p$. Taking $\delta=2^{-(n-p+1)}\delta_p(U)$, we obtain
\[\label{concentr}
\int_{U\cap V_\vep}\al_\vep^p\wedge\omega^{n-p}\wedge\sigma
\geq\frac{C_0\delta}{N}\bigl(\delta_p(U)-2^{n-p}\delta\bigr)>0.
\]
The total mass is uniformly bounded because
$$
\int_M\al_\vep^p\wedge\omega^{n-p}\wedge\sigma
=\int_M(\al+\vep\omega)^p\wedge\omega^{n-p}\wedge\sigma\leq C.
$$
Taking a weak limit gives a closed positive basic current $\Theta\in[\al]^p$. Apply \eqref{concentr} on relatively compact regular patches away from the other components of $V$. As in the proof of Lemma~\ref{lem:regularization lemma}, $\Theta$ has positive mass on each irreducible component $V_j$. Theorem~\ref{thm:Skoda ElMir} and the support theorem give $\indicator_V\Theta=\sum_j c_j[V_j]$ with $c_j>0$. Taking $\delta_V=\min_j c_j$ proves the assertion.
\end{proof}

On a Sasaki manifold, the divisor construction gives the following bigness criterion.
\begin{thm}\label{mass concentration}
Let $(S,\mathcal F,\eta)$ be a Sasaki manifold with $\omega=\frac{1}{2}d\eta$. Suppose that $[\al]\in H_B^{1,1}(S,\RR)$ is transverse nef and that $\int_S\al^n\wedge\eta>0$. Then $[\al]$ contains a transverse K\"ahler current, i.e., a closed basic current $T$ satisfying $T\geq\delta\omega$ for some $\delta>0$.
\end{thm}
\begin{proof}
Take nonzero homogeneous holomorphic function $F$ on $C(S)$ of weight $\la>0$, and write $f=F|_S$ and $V=\Div(f)$. With $\omega=\frac12d\eta$ and $a_\la=\la/\pi$, Example~\ref{ex:line} and Lemma~\ref{lem:cone-function} identify $f$ as a basic section of $L_\la$ with $c_{1,B}(L_\la,h)=a_\la\omega$. Proposition~\ref{prop:basic-PL} gives
$$
[V]=a_\la\omega+\nddbarb\log|f|_h^2 .
$$
By Proposition~\ref{appl. of approx}, after absorbing the vanishing multiplicities into the positive constant, there is a closed positive current $\Theta\in[\al]$ such that $\Theta\geq\delta_V[V]$. Therefore the current
$$
T=\Theta-\delta_V\nddbarb\log|f|_h^2\in[\al]
$$
satisfies $T\geq\delta_Va_\la\omega$.
\end{proof}

\section{Regularization}
We approximate closed basic $(1,1)$-currents by currents with logarithmic poles. The construction follows closely the techniques of \cite[Section~3]{D92}, with certain modification to obtain basic currents.
\begin{thm}\label{log approx}
Let $(S,\sF,\eta)$ be a compact, homologically orientable, transversely K\"ahler manifold with transverse K\"ahler form $\omega$. Let $T=\al+\ddbarb\psi$ be a closed basic $(1,1)$-current, where $\al$ is smooth and $\psi$ is a basic quasi-plurisubharmonic function. Suppose that $T\geq\ga$ for a continuous real basic $(1,1)$-form $\ga$ representing a class in $H^{1,1}_B(S,\RR)$. Then there exist currents $T_k=\al+\ddbarb\psi_k$ in the class $[\al]$ with the following properties.
\begin{enumerate}[(i)]
\item\label{thm reg1} Each $\psi_k$ is smooth on the complement of a transverse subvariety $Z_k\subset S$, and $Z_k\subseteq Z_{k+1}$ for every $k$.
\item\label{thm reg2} The currents satisfy $T_k\geq\ga-\delta_k\omega$, where $\delta_k\downarrow0$.
\item\label{thm reg3} The sequence $\psi_k$ decreases pointwise to $\psi$, and $T_k$ converges weakly to $T$.
\item\label{thm reg4} Each $\psi_k$ has logarithmic poles along $Z_k$. More precisely, every $x\in Z_k$ has a foliated coordinate neighborhood $U$ on which
$$\psi_k=\la_k\log\!\left(\sum_l|g_{k,l}|^2\right)+O(1),$$
where the $g_{k,l}$ are basic holomorphic functions on $U$ and $\la_k>0$.
\item\label{thm reg5} Moreover we assume that $(S,\sF,\xi)$ is a Sasaki manifolds. Then for every $k$, there exist a proper modification $\mu_k:\widetilde S_k\to S$, obtained by a sequence of equivariant blow-ups along smooth centers, and an effective basic divisor $D_k=\sum_j a_{k,j}D_{k,j}$ with simple normal crossings, such that locally on $\widetilde S_k$,
$$\psi_k\circ\mu_k=\la_k\sum_j a_{k,j}\log|s_{k,j}|^2+F_k,$$
where $F_k$ is smooth and $s_{k,j}$ is a local defining function for $D_{k,j}$.
\end{enumerate}
\end{thm}

We begin with the local estimates. Replacing $T$ by $T-\al$ and $\ga$ by $\ga-\al$, we may assume that $T=\ddbarb\psi\geq\ga$. We restore $\al$ at the end of the proof.

Fix $\delta>0$. Choose foliated charts $B_i'\Subset B_i''\Subset B_i$ such that the $B_i'$ cover $S$. In each chart let $\tau_i$ denote the transverse coordinate map, with image $B(a_i,2\delta)\subset\CC^n$, and take $B_i'$ to have transverse radius $\delta$. By uniform continuity of $\ga$, we can choose constant-coefficient real $(1,1)$-forms $\ga_i$ in transverse coordinates such that
    \begin{equation}\label{eq:gammaapprox}
 0\leq\gamma-\tau_i^*\gamma_i\leq2\vep(\delta)\omega
 \quad\text{on }B_i,
 \qquad \vep(\delta)\to0 \text{ as } \delta\to 0.
\end{equation}
Choose a real quadratic polynomial $\widetilde\gamma_i$ satisfying $\ddbar\widetilde\gamma_i=\gamma_i$ in these coordinates. Writing $\psi$ for its expression on the transverse slice, set
\[\label{eqn:phi_i}
 \varphi_i=\psi-\widetilde\gamma_i.
\]
Then $\ddbar\varphi_i\geq0$ by \eqref{eq:gammaapprox}, so $\varphi_i$ is plurisubharmonic and its pullback to $B_i$ is basic.

Work on a bounded pseudoconvex transverse coordinate domain $\Omega\subset\CC^n$. For a plurisubharmonic function $\psi$ on $\Omega$ and $m\geq1$, set
$$
 \sH_\Omega(m\psi)=\left\{f\in\mathcal O(\Omega):
 \|f\|_{\Omega,m}^2=\int_\Omega |f|^2e^{-2m\psi}\,dV<\infty\right\}.
$$
Here $dV$ denotes Euclidean volume on the transverse slice. For an orthonormal basis $(\sigma_{m,\ell})_{\ell\geq1}$ of $\sH_\Omega(m\psi)$, define
\begin{equation}\label{eq:bergmanlocal}
 u_m(x)=\frac1{2m}\log\sum_{\ell\geq1}|\sigma_{m,\ell}(x)|^2.
\end{equation}
The norm of the point-evaluation functional gives
\[\label{iden:Parseval}
 u_m(x)=\sup_{\|f\|_{\Omega,m}\leq1}\frac1m\log|f(x)|.
\]
The following local approximation result is \cite[Proposition~3.1]{D92} applied on a transverse slice.
\begin{lem}\label{lem:bergman approx}
The functions $u_m$ have logarithmic singularities. There are constants $C_1,C_2>0$, independent of $m$, with the following properties.
\begin{enumerate}
\item For $x\in\Omega$ and $0<r<\operatorname{dist}(x,\partial\Omega)$,
$$
 \psi(x)-\frac{C_1}{m}\leq u_m(x)\leq
 \sup_{|\zeta-x|<r}\psi(\zeta)+\frac1m\log\frac{C_2}{r^n}.
$$
In particular, $u_m\to\psi$ pointwise and in $L^1_{\mathrm{loc}}(\Omega)$.
\item For every $x\in\Omega$,
$$\nu(\psi,x)-\frac{n}{m}\leq\nu(u_m,x)\leq\nu(\psi,x).$$
\end{enumerate}
\end{lem}
Applying Lemma~\ref{lem:bergman approx} to $\varphi_j$ in \eqref{eqn:phi_i} gives
$$
 \varphi_{j,m}
 =\frac1{2m}\log\sum_{\ell\geq1}|\sigma_{j,m,\ell}|^2.
$$
\subsection*{Gluing}
Take smooth cutoff functions $0\leq\theta_i\leq1$ supported in $B_i''$, with $\theta_i=1$ on $B_i'$.

\begin{lem}[{cf.\ \cite[Lemma~3.5]{D92}}]\label{lem:gluing}
Let $w_i$ be basic quasi-plurisubharmonic functions on the charts $B_i$, with $\ddbarb w_i\geq\ga$ for a real basic $(1,1)$-form $\ga$ on $S$. Suppose that for each $i$ there is a constant $C_i$ such that
$$w_i(x)\leq C_i+\max_{k\ne i,\,x\in B'_k}w_k(x),\qquad x\in B_i''\setminus B_i'.$$
Let $d\vartheta$ be normalized Haar measure on $\mathbb T$. The function
$$w(p)=\int_{\mathbb T}\log\!\left(\sum_i\theta_i^2(t\cdot p)e^{w_i(t\cdot p)}\right)\,d\vartheta(t)$$
is basic and quasi-plurisubharmonic. Moreover, $\ddbarb w\geq\ga-A\omega$, where $A$ depends on the cutoff functions and the constants $C_i$.
\end{lem}

\begin{proof}
Choose $A_i\geq0$ so that on each transverse slice
\[\label{ineq:cutoof bound}
\sqrt{-1}(\theta_i\db\dbarb\theta_i-\db\theta_i\wedge\dbarb\theta_i)\geq-A_i\omega\quad\text{on } B_i''.
\]
Set $\rho=\sum_i\theta_i^2e^{w_i}$ and $\zeta_i=\theta_i\db w_i+2\db\theta_i$. Direct differentiation gives
$$\db\dbarb\log\rho
 =\frac{\sum_{j<k}e^{w_j+w_k}
 |\theta_j\zeta_k-\theta_k\zeta_j|^2}{\rho^2}
 +\frac{\sum_i\theta_i^2e^{w_i}\db\dbarb w_i}{\rho}
 +\frac{2\sum_ie^{w_i}
 (\theta_i\db\dbarb\theta_i-
 \db\theta_i\wedge\dbarb\theta_i)}{\rho}.$$
After multiplication by $\sqrt{-1}$, the first term is semipositive and the second is bounded below by $\ga$. The cutoff term for the index $j$ is supported in $B_j''\setminus B_j'$. At a point $x$ in this set, choose $k\ne j$ with $x\in B_k'$, $\theta_k(x)=1$, and $w_j(x)\leq C_j+w_k(x)$. Then
\[\label{ineq:gluing domi}
 \frac{e^{w_j(x)}}{\rho(x)}\leq e^{C_j}.
\]
Taking $A=2\sum_i A_i e^{C_i}$ and using \eqref{ineq:cutoof bound} and \eqref{ineq:gluing domi} gives $\ddbarb\log\rho\geq\ga-A\omega$. Averaging the inequality over the torus gives the claimed bound, since $\ga$ and $\omega$ are invariant.
\end{proof}

 The next lemma is about controlling the difference between local approximations, for this purpose we define a new local functions $\widetilde{w}_{j,m}.$ 
Write $D_j=B(a_j,2\delta)\subset\CC^n$ for the transverse ball of
$B_j$. Choose the local lower approximation to $\gamma$ on $D_j$ so that
$\varphi_j=\psi-\widetilde\gamma_j$ is plurisubharmonic there.
Let $(\sigma_{j,m,\ell})_\ell$ be an orthonormal basis for the
holomorphic functions on $D_j$ of finite squared norm
$\|h\|_{B_j,m}^2=\int_{D_j}|h|^2e^{-2m\varphi_j}\,dV_j$.
Set $K_{j,m}=\sum_\ell|\sigma_{j,m,\ell}|^2$ and
$\widetilde w_{j,m}=2m\widetilde\gamma_j+\log K_{j,m}$.
The following comparison lemma is the transverse analogue of
\cite[Lemma~3.6]{D92}.

\begin{lem}\label{lem:compare}
On $B''_j\cap B''_k$, the kernels $K_{j,m}$ and $K_{k,m}$ have the
same zero set. Wherever they are positive,
\begin{equation*}
 |\widetilde w_{j,m}(x)-\widetilde w_{k,m}(x)|
 \le (2n+2)\log m+C_{jk}(\delta),\qquad m\ge1,
\end{equation*}
with $C_{jk}(\delta)$ independent of $x$ and $m$.
\end{lem}

\begin{proof}
Fix $x\in B''_j\cap B''_k$ and $h\in\mathcal H_{D_k}(m\varphi_k)$.
Write $r(y)=|z^j(y)-z^j(x)|$ and $G=\widetilde\gamma_j-\widetilde\gamma_k$
in the $j$-coordinates. The compact set
$\overline{B''_j}\cap\overline{B''_k}\subset B_j\cap B_k$ admits a finite cover by foliated coordinate neighborhoods. 

Hence for some uniform
$s>0$ each ball $\{r<s\}$ is identified with a subset of $D_k$, with
$|\nabla G|\le L$ and $dV_j\le J\,dV_k$ there. Since $\psi$ is basic,
$\varphi_j=\varphi_k-G$.

Rescale a fixed cutoff profile to obtain $0\le\chi\le1$ supported in $\{r<s/m\}$, equal to one on
$\{r\le s/(2m)\}$, with $|\dbarb\chi|_j\le C_\chi m/s$.
Set $A_m(x)=\{s/(2m)\le r<s/m\}$ and
$$\phi=\phi_{j,m,x}=2m\varphi_j+|z^j-a_j|^2+2n\log r.$$
The derivative of $\chi$ is supported in $A_m(x)$, where
$r^{-2n}\le(2m/s)^{2n}$. On the whole cutoff ball the mean value
theorem gives $m|G(y)-G(x)|\le Ls$. Thus
\begin{equation}\tag{*}\label{ineq:1form}
\begin{aligned}
 \int_{D_j}|h\dbarb\chi|_j^2e^{-\phi}\,dV_j
 &=\int_{A_m(x)} |h|^2|\dbarb\chi|_j^2
     \frac{e^{-|z^j-a_j|^2}}{r^{2n}}e^{-2m\varphi_j}\,dV_j\\
 &\le (C_\chi m/s)^2(2m/s)^{2n}
     \int_{A_m(x)}|h|^2e^{-2m\varphi_j}\,dV_j\\
 &\le C_1m^{2n+2}\int_{A_m(x)}|h|^2e^{-2m\varphi_k}e^{2mG(y)}\,dV_k\\
 &\le C_2m^{2n+2}e^{2mG(x)}
     \int_{A_m(x)}|h|^2e^{-2m\varphi_k}\,dV_k .
\end{aligned}
\end{equation}

We apply H\"ormander's $L^2$ theorem~\cite[Theorem~A.1]{D92} on the
pseudoconvex transverse ball $D_j=B(a_j,2\delta)$ to $g=h\dbarb\chi$,
extended by zero, with the weight
$\phi_{j,m,x}(y)=2m\varphi_j(y)+|z^j(y)-a_j|^2+2n\log|z^j(y)-z^j(x)|$.
In transverse coordinates $g=\dbarb(\chi h)$ is $\dbarb$-closed
and has finite weighted norm by \eqref{ineq:1form}. Since
$\varphi_j$ and $\log r$ are plurisubharmonic,
$\mathrm{i}\db\dbarb\phi_{j,m,x}\ge
\mathrm{i}\db\dbarb|z^j-a_j|^2=:\omega_{\mathrm E}$
as currents. Apply the $(n,1)$ estimate for the trivial flat line bundle
to $g\wedge\Omega_j$, where $\Omega_j=dz^j_1\wedge\cdots\wedge dz^j_n$.
Writing the solution as $f\Omega_j$ and cancelling the constant norm of
$\Omega_j$ gives $\dbarb f=g$ on $D_j$ and
\begin{equation}\label{ineq:Hor1form}
 \int_{D_j}|f|^2e^{-\phi_{j,m,x}}\,dV_j
 \le \int_{D_j}|h\dbarb\chi|_j^2e^{-\phi_{j,m,x}}\,dV_j .
\end{equation}
Near $x$, $f$ is holomorphic and $\varphi_j$ is bounded above.
If $f(x)\ne0$, the left-hand side would dominate a positive multiple
of $\int_0^\epsilon r^{-2n}r^{2n-1}\,dr=\infty$. Thus $f(x)=0$.
Since $|z^j-a_j|\le2\delta$ and $r\le4\delta$ throughout $D_j$,
\begin{equation}\label{ineq:diff weight}
 e^{-2m\varphi_j}=e^{-\phi}e^{|z^j-a_j|^2}r^{2n}
 \le M_\delta e^{-\phi}\quad (y\ne x),\qquad
 M_\delta=e^{4\delta^2}(4\delta)^{2n}.
\end{equation}
Combining \eqref{ineq:diff weight}, \eqref{ineq:Hor1form}, and
\eqref{ineq:1form}, and using $A_m(x)\subset D_k$, gives
\begin{equation}\label{ineq:main}
\begin{aligned}
 \|f\|_{B_j,m}^2
 &\le M_\delta\int_{D_j}|f|^2e^{-\phi}\,dV_j\\
 &\le M_\delta\int_{D_j}|h\dbarb\chi|_j^2e^{-\phi}\,dV_j\\
 &\le C_\delta m^{2n+2}e^{2mG(x)}\|h\|_{B_k,m}^2,\qquad
 C_\delta=M_\delta\frac{2^{2n}C_\chi^2J}{s^{2n+2}}e^{2Ls}.
\end{aligned}
\end{equation}
Indeed, $C_1=2^{2n}C_\chi^2J/s^{2n+2}$ and $C_2=C_1e^{2Ls}$
suffice in \eqref{ineq:1form}. Since $s,J,L$ are uniform on the overlap
and the cutoff profile is fixed, $C_\delta=M_\delta C_2$ is independent
of $m$ and $x$. Taking the maximum over chart pairs gives a uniform
constant for the finite cover.

Extend $\chi h$ by zero and put $h'=\chi h-f$. Then $h'$ is
holomorphic on $D_j$ and $h'(x)=h(x)$. The same weight comparison on
$\{r<s/m\}$ gives
$$\|\chi h\|_{B_j,m}^2\le Je^{2Ls}e^{2mG(x)}\|h\|_{B_k,m}^2.$$
By the triangle inequality and \eqref{ineq:main},
$\|h'\|_{B_j,m}^2\le C m^{2n+2}e^{2mG(x)}\|h\|_{B_k,m}^2$.
Using $|h(x)|^2=|h'(x)|^2\le K_{j,m}(x)\|h'\|_{B_j,m}^2$
and taking the supremum over $\|h\|_{B_k,m}\le1$ gives
\begin{equation*}
 e^{2m\widetilde\gamma_k(x)}K_{k,m}(x)
 \le C m^{2n+2} e^{2m\widetilde\gamma_j(x)}K_{j,m}(x).
\end{equation*}
Exchanging $j,k$ gives the common zero set. Taking logarithms where
the kernels are positive proves the estimate.
\end{proof}

\subsection*{Global approximation and convergence}
Fix $\delta>0$ and use the foliated charts and local Bergman spaces
chosen above. We take the transverse balls relatively compact in
slightly larger coordinate balls on which
$\vp_j=\psi-\widetilde\ga_j$ is plurisubharmonic.
Translate the transverse coordinates so that each $z^j$ is centered
at the origin, and write
$$
 K_{j,m}=\sum_\ell|\sigma_{j,m,\ell}|^2,\qquad
 w_{j,m}=2m\widetilde\ga_j+\sqrt m\,(\delta^2-|z^j|^2)
                   +\log K_{j,m},
$$
where $\ddbar\widetilde\ga_j=\ga_j$ in transverse coordinates.

We choose the fixed cutoffs in Lemma~\ref{lem:gluing} as follows.
Take $\rho_j\in C^\infty_c(B_j'')$ with $0\le\rho_j\le1$ and
$\rho_j=1$ near $\overline{B_j'}$. Choose a smooth nonnegative
function $f$ on $(0,1]$ such that
$f(s)=s^{-4}$ for $s\le1/4$ and $f(s)=0$ for $s\ge1/2$, and set
$$
 \theta_j=
 \begin{cases}
  e^{-f(\rho_j)},&\rho_j>0,\\
  0,&\rho_j=0.
 \end{cases}
$$
Then $\theta_j$ is smooth, compactly supported in $B_j''$, and
equal to one near $\overline{B_j'}$. Define
$$
 Q_{m,\delta}=\sum_j\theta_j^2e^{w_{j,m}},\qquad
 w_{m,\delta}=\log Q_{m,\delta},\qquad
 \psi_{m,\delta}(p)=\frac1{2m}
       \int_{\mathbb T}w_{m,\delta}(t\cdot p)\,d\vartheta(t).
$$
Here $d\vartheta$ is the normalized Haar measure on $\mathbb T$.

The local $L^2$ generation theorem for multiplier ideals identifies
the ideal generated by the Bergman systems with
$\mathcal J_m=\mathcal I(m\psi)$ on foliated charts: the smooth shift $\widetilde\ga_j$ does not change local integrability. Thus $\mathcal J_m$ is coherent, independent of the covering and of $\delta$, and $\mathbb T$-invariant. Put $Z_m=V(\mathcal J_m)$. The function $Q_{m,\delta}$ is smooth and nonnegative, with zero set $Z_m$. Since $Z_m$ is invariant, the average $\psi_{m,\delta}$ is smooth and basic on $S\setminus Z_m$. Moreover, if $y\to x\in Z_m$, compactness of $\mathbb T$ gives
$$
 \sup_{t\in\mathbb T}Q_{m,\delta}(t\cdot y)\longrightarrow0,
 \qquad
 \psi_{m,\delta}(y)
 \le\frac1{2m}\log\sup_{t\in\mathbb T}Q_{m,\delta}(t\cdot y)
 \longrightarrow-\infty.
$$

Choose compact subsets $K_j\Subset B_j'$ that still cover $S$. On each $K_j$, we have $\theta_j=1$ and
$\delta^2-|z^j|^2\ge2c'_\delta>0$, with $c'_\delta$ uniform over
the finite covering. Lemma~\ref{lem:bergman approx} gives
$$
 \frac1{2m}w_{m,\delta}
 \ge\widetilde\ga_j+\vp_{j,m}
              +\frac{\delta^2-|z^j|^2}{2\sqrt m}
 \ge\psi-\frac{C_\delta}{m}+\frac{c'_\delta}{\sqrt m}.
$$
Hence $\psi_{m,\delta}\ge\psi$ for fixed $\delta$ and sufficiently
large $m$, with strict inequality where $\psi$ is finite.
Conversely, if $N(\delta)$ is the maximal number of overlapping
charts, then
$$
 \frac1{2m}w_{m,\delta}(x)
 \le\max_{j:\,\theta_j(x)>0}
       \bigl(\widetilde\ga_j+\vp_{j,m}\bigr)(x)
       +\frac{\delta^2}{2\sqrt m}
       +\frac{\log N(\delta)}{2m}.
$$
The local upper estimate and the bounded first derivatives of
$\widetilde\ga_j$ therefore give, for sufficiently small $r>0$,
\[\label{eq:globalupper}
 \frac1{2m}w_{m,\delta}(x)
 \le\sup_{d(\zeta,x)<r}\psi(\zeta)
       +C_\delta r+\frac1m\log\frac{C_\delta}{r^n}
       +\frac{C_\delta}{\sqrt m}.
\]
We use a $\mathbb T$-invariant metric in this estimate. Since
$\psi$ is invariant, the same upper bound holds for
$\psi_{m,\delta}$. Taking $r=m^{-1}$ proves pointwise convergence
to $\psi$ for fixed $\delta$. The uniform upper bound and the
integrable lower bound $\psi$ also give $L^1$ convergence.

We now estimate the cutoff terms in the calculation of
Lemma~\ref{lem:gluing}. All differentiations before averaging
are taken on local transverse sections, with restrictions
understood. By compactness, the constants are uniform under
translations by $\mathbb T$.

On $\{\theta_j>0\}$, put $L_j=-\log\theta_j=f(\rho_j)$.
Near $\rho_j=0$, we have
$f'(\rho_j)=-4\rho_j^{-5}$ and
$f''(\rho_j)=20\rho_j^{-6}$. Since the first and second
derivatives of $\rho_j$ are uniformly bounded, the cutoff
construction gives
$$
 \ddbarb\log\theta_j
 \ge-C_\delta(1+L_j^{3/2})\omega.
$$

Fix $x\notin Z_m$ and choose $k$ with $x\in K_k$, so that
$\theta_k(x)=1$. For every $j$ with $\theta_j(x)>0$,
Lemma~\ref{lem:compare}, on $B_j''\cap B_k''$, gives
$$
 w_{j,m}(x)-w_{k,m}(x)
 \le C_\delta+(2n+2)\log m+\delta^2\sqrt m
 \le A_\delta\sqrt m
$$
for sufficiently large $m$. Set
$p_j=\theta_j^2e^{w_{j,m}}/Q_{m,\delta}$. Then
$$
 0\le p_j\le\min\{1,e^{A_\delta\sqrt m-2L_j}\}.
$$
The elementary estimate
$$
 \min\{1,e^{A-2L}\}(1+L^{3/2})
 \le C(1+A^{3/2}),\qquad A,L\ge0,
$$
obtained by considering $L\le A+1$ and $L>A+1$, yields
$$
 p_j(1+L_j^{3/2})\le C_\delta m^{3/4}.
$$

Omitting the nonnegative square term in the logarithmic-sum
identity of Lemma~\ref{lem:gluing}, we obtain
$$
 \ddbarb\log Q_{m,\delta}
 \ge\sum_j p_j\ddbarb w_{j,m}
       +2\sum_j p_j\ddbarb\log\theta_j.
$$
Since
$$
 \ddbarb w_{j,m}
 \ge2m\ga-
       \bigl(4m\vep(\delta)+C_\delta\sqrt m\bigr)\omega
$$
and $\sum_jp_j=1$, it follows that
$$
 \ddbarb\log Q_{m,\delta}
 \ge2m\ga-
       \bigl(4m\vep(\delta)
             +C_\delta\sqrt m+C'_\delta m^{3/4}\bigr)\omega.
$$
At a zero of a cutoff, its summand and derivatives vanish by
flatness, so the estimate extends there by continuity.
Dividing by $2m$ and averaging over $\mathbb T$, using the
invariance of $\ga$ and $\omega$, gives
$$
 \ddbarb\psi_{m,\delta}
 \ge\ga-
       \bigl(2\vep(\delta)+C_\delta m^{-1/4}\bigr)\omega
 \qquad\text{on }S\setminus Z_m,
$$
after increasing $C_\delta$.

The previously established upper bound and the limit $-\infty$
along $Z_m$ give the quasi-plurisubharmonic extension on each
transverse chart. The same lower bound therefore holds as an
inequality of currents on $S$.

 Restoring $\al$ and writing $\ga$
again for the original lower bound gives
\[\label{eqn:global lower}
 T_{m,\delta}:=\al+\ddbarb\psi_{m,\delta}
 \ge\ga-\bigl(2\vep(\delta)+C_\delta m^{-1/4}\bigr)\omega.
\]

We now choose the final sequence directly from the family
$\psi_{m,\delta}$. Fix $\delta_k\downarrow0$ such that
$$
 2\vep(\delta_k)\le2^{-k},
$$
and fix all the corresponding coverings.

On a fixed transverse ball $D\subset\CC^n$, diagonal
Ohsawa--Takegoshi extension on $D\times D$ with weight
$2a\vp(z)+2b\vp(w)$, followed by product point evaluation, gives
$$
 K_{a+b}\le C_DK_aK_b,\qquad C_D\ge1,
$$
by \cite[Appendix, Prop.~A.3]{D92}. The fixed coordinate volume
factors are absorbed into $C_D$. Iterating, for
$\nu\in\mathbb N$, gives
$$
 K_{\nu m}\le C_D^{\nu-1}K_m^\nu,\qquad
 \frac{\log K_{\nu m}}{2\nu m}
 \le\frac{\log K_m+\log C_D}{2m}.
$$
At kernel zeros, we use the multiplicative form of the inequality.
Apply this estimate on a chart of the $(k+1)$st covering, and then
compare at level $m$ with a chart of the $k$th covering whose
compact core contains the point. The proof of
Lemma~\ref{lem:compare} applies on their relatively compact
overlap, with constants depending on the two fixed coverings.

On a chart of transverse radius $2\delta$, we have
$$
 \bigl|\delta^2-|z^j|^2\bigr|\le3\delta^2.
$$
Since $0\le\theta_j\le1$ and some cutoff is one on each covering
core, the preceding comparisons and the finite log-sum estimate
give, after averaging,
\begin{align*}
 \psi_{\nu m,\delta_{k+1}}
 &\le\psi_{m,\delta_k}
       +C'_k\frac{1+\log m}{m}
       +\frac{3\delta_k^2}{2\sqrt m}
       +\frac{3\delta_{k+1}^2}{2\sqrt{\nu m}}\\
 &\le\psi_{m,\delta_k}
       +C_k\left(\frac{1+\log m}{m}+\frac1{\sqrt m}\right).
\end{align*}
For each $k$, this holds for all sufficiently large $m$ and all
$\nu\ge1$, with $C_k$ independent of $m$, $\nu$, and the point
of evaluation.

Starting with $m_0=1$, choose recursively
$m_k\in m_{k-1}\mathbb N$, with $m_k>m_{k-1}$, sufficiently large
that
$$
 C_k\left(\frac{1+\log m_k}{m_k}+\frac1{\sqrt{m_k}}\right)
 \le2^{-k},
 \qquad
 C_{\delta_k}m_k^{-1/4}\le2^{-k}.
$$
We also require that all the fixed-cover estimates apply,
$\psi_{m_k,\delta_k}\ge\psi$, and the error in
\eqref{eq:globalupper}, with $r=m_k^{-1}$, is at most $2^{-k}$.
These conditions hold for every sufficiently large $m$, so they
can be imposed while preserving divisibility. All coverings have
already been fixed; hence $C_k$ is known when $m_k$ is chosen.

Define
$$
 \psi_k:=\psi_{m_k,\delta_k}+2^{1-k},
 \qquad
 T_k:=\al+\ddbarb\psi_k.
$$
With $\nu_k=m_{k+1}/m_k\in\mathbb N$, the comparison between
consecutive coverings gives
\begin{align*}
 \psi_{k+1}
 &=\psi_{\nu_km_k,\delta_{k+1}}+2^{-k}\\
 &\le\psi_{m_k,\delta_k}+2^{-k}+2^{-k}
 =\psi_k.
\end{align*}
Moreover, the core lower bound and \eqref{eq:globalupper} give
$$
 \psi(x)\le\psi_k(x)
 \le\sup_{d(\zeta,x)<m_k^{-1}}\psi(\zeta)+3\cdot2^{-k}.
$$
Thus $\psi_k\downarrow\psi$ pointwise. The uniform upper bound
and the integrable lower bound $\psi$ also give convergence in
$L^1$, and consequently $T_k\to T$ weakly.

Since the added constants have zero basic complex Hessian,
\eqref{eqn:global lower} yields
$$
 T_k
 \ge\ga-
       \bigl(2\vep(\delta_k)+C_{\delta_k}m_k^{-1/4}\bigr)\omega
 \ge\ga-2^{1-k}\omega.
$$
For this final sequence, put
$$
 Z_k:=V(\mathcal J_{m_k})=\{\psi_k=-\infty\}.
$$
The construction gives smoothness of $\psi_k$ on $S\setminus Z_k$,
and monotonicity gives
$$
 Z_k\subseteq Z_{k+1},
 \qquad
 \sqrt{\mathcal J_{m_k}}
 \supseteq\sqrt{\mathcal J_{m_{k+1}}}.
$$
This proves parts~\eqref{thm reg1}, \eqref{thm reg2}, and
\eqref{thm reg3} of Theorem~\ref{log approx}.

For the singularity description, fix $k$. In the following
expressions, $B_j$, $z^j$, $\theta_j$, and $\widetilde\ga_j$
refer to the covering with radius $\delta_k$. Write
$$
 a_{j,k}
 =\theta_j^2
   \exp\!\left(
      2m_k\widetilde\ga_j
      +\sqrt{m_k}\,(\delta_k^2-|z^j|^2)
   \right),
 \qquad
 Q_k:=Q_{m_k,\delta_k}
     =\sum_j a_{j,k}\sum_\ell|\sigma_{j,m_k,\ell}|^2.
$$
The definition of the final sequence gives
$$
 \psi_k(p)
 =\frac1{2m_k}\int_{\mathbb T}\log Q_k(t\cdot p)\,d\vartheta(t)
      +2^{1-k}.
$$

Take a $\mathbb T$-equivariant log resolution of
$\mathcal J_{m_k}$,
$$
 \mu_k:S_k\longrightarrow S,\qquad
 \mathcal J_{m_k}\sO_{\sF,S_k}=\sO_{\sF,S_k}(-D_k),
$$
where $D_k$ is an effective simple normal-crossings foliated
divisor. Functorial principalization on the transverse charts
is compatible with their transition maps and lifts the
$\mathbb T$-action.

Let $W\subset S_k$ be a foliated coordinate neighborhood on which
$D_k$ has a basic holomorphic defining function $s_{D_k}$.
Local point-evaluation bounds show that
$(\sigma_{j,m_k,\ell})_\ell$ is a holomorphic map into $\ell^2$.
Since $\mathcal J_{m_k}$ is invariant and $\mu_k$ principalizes
it, we can write, wherever $t\cdot\mu_k(y)\in B_j$,
$$
 (\sigma_{j,m_k,\ell}(t\cdot\mu_k(y)))_\ell
 =s_{D_k}(y)\,\boldsymbol h_{j,k}(t,y).
$$
Locally $s_{D_k}$ is a monomial times a holomorphic unit.
Division of the Hilbert-valued Taylor series by this monomial
shows that $\boldsymbol h_{j,k}$ is jointly smooth in $(t,y)$
and holomorphic in the transverse variables. Its components
have no common zero, since they generate the unit ideal after
division by $s_{D_k}$. Hence
$$
 G_k(t,y)
 :=\frac{Q_k(t\cdot\mu_k(y))}{|s_{D_k}(y)|^2}
 =\sum_j a_{j,k}(t\cdot\mu_k(y))
          \|\boldsymbol h_{j,k}(t,y)\|_{\ell^2}^2
$$
extends smoothly to $\mathbb T\times W$ and is strictly positive.
Indeed, each summand extends by zero outside its coordinate
domain, and at every image point some cutoff is positive.
Averaging therefore gives
\[\label{eq:mod psim}
 \psi_k\circ\mu_k
 =\frac1{2m_k}\log|s_{D_k}|^2+F_k,\qquad
 F_k(y)
 =2^{1-k}
   +\frac1{2m_k}\int_{\mathbb T}\log G_k(t,y)\,d\vartheta(t).
\]
The remainder $F_k$ is smooth and basic on $W$.

Fix a relatively compact neighborhood $V\Subset B_j'$.
On each coordinate neighborhood above $V$,
$$
 \left(\sum_\ell|\sigma_{j,m_k,\ell}|^2\right)\circ\mu_k
 =|s_{D_k}|^2
      \|\boldsymbol h_{j,k}(e,\cdot)\|_{\ell^2}^2,
$$
where $e$ is the identity of $\mathbb T$. Therefore
$$
 \frac{e^{2m_k\psi_k\circ\mu_k}}
      {\left(\sum_\ell|\sigma_{j,m_k,\ell}|^2\right)\circ\mu_k}
 =
 \frac{e^{2m_kF_k}}
      {\|\boldsymbol h_{j,k}(e,\cdot)\|_{\ell^2}^2}
$$
extends smoothly and positively across $D_k$. These ratios
agree on overlaps. Properness of $\mu_k$ and compactness of
$\mu_k^{-1}(\overline V)$ give constants $A_V,B_V>0$ such that
\[\label{eq:twosidedbergman}
 A_V\sum_{\ell\ge1}|\sigma_{j,m_k,\ell}|^2
 \le e^{2m_k\psi_k}
 \le B_V\sum_{\ell\ge1}|\sigma_{j,m_k,\ell}|^2
 \qquad\text{on }V.
\]
The constants may depend on the fixed $k$ and $V$.
Taking logarithms gives
\[\label{eq:actualsum}
 \psi_k
 =\frac1{2m_k}\log\sum_{\ell\ge1}
          |\sigma_{j,m_k,\ell}|^2+O(1).
\]
Choose finite local generators $g_{k,1},\ldots,g_{k,N_k}$ of
$\mathcal J_{m_k}$. Their pullbacks divided by $s_{D_k}$ also
generate the unit ideal. The same comparison on the resolution
therefore gives
$$
 C^{-1}\sum_{\nu=1}^{N_k}|g_{k,\nu}|^2
 \le\sum_{\ell\ge1}|\sigma_{j,m_k,\ell}|^2
 \le C\sum_{\nu=1}^{N_k}|g_{k,\nu}|^2.
$$
Thus
\[\label{eq:weakcorrect}
 \psi_k
 =\frac1{2m_k}
      \log\!\left(\sum_{\nu=1}^{N_k}|g_{k,\nu}|^2\right)+O(1).
\]

By the basic Poincar\'e--Lelong formula in
Proposition~\ref{prop:basic-PL}, \eqref{eq:mod psim} gives locally
$$
 \mu_k^*T_k
 =\frac{\pi}{m_k}[D_k]+\mu_k^*\al+\ddbarb F_k.
$$

The smooth remainder $F_k$ depends on the choice of local defining
functions $s_{D_k}$. Since any two such choices differ by a
nowhere-vanishing basic holomorphic factor, their corresponding
remainders differ by a pluriharmonic function. Hence
$\ddbarb F_k$ defines a globally well-defined smooth basic
$(1,1)$-form. Taking $\la_k=(2m_k)^{-1}$ proves
parts~\eqref{thm reg4} and~\eqref{thm reg5}
of Theorem~\ref{log approx}, completing the proof.

\section{Numerical criteria}\label{sec:num cr}

We use a transverse version of the extension and gluing argument of P\u{a}un~\cite{Pau} and Demailly--P\u{a}un~\cite[Proposition~3.3]{DP}. For a closed positive current $T$, write $E_c(T)=\{x:\nu(T,x)\geq c\}$ for its Lelong upper level set.

\begin{prop}\label{gluing}
Let $(S,\sF)$ be a compact, homologically orientable, transversely holomorphic foliated manifold in the setting above, and let $[\alpha]\in H^{1,1}_B(S,\RR)$,
\begin{enumerate}[(1)]
 \item If $[\alpha]|_Y$ is transverse K\"ahler on a foliated subvariety $Y\subseteq S$, then $[\alpha]$ has a smooth representative $\alpha+\ddbarb\varphi$ that is transverse K\"ahler on a neighborhood of $Y$.
 \item If the restrictions of $[\alpha]$ to $Y_1$ and $Y_2$ are transverse K\"ahler (respectively, transverse nef), then its restriction to $Y_1\cup Y_2$ is transverse K\"ahler (respectively, transverse nef).
 \item Suppose $[\alpha]$ contains a transverse K\"ahler current $T$. If $[\alpha]|_Y$ is transverse K\"ahler for every irreducible foliated subvariety $Y$ contained in some $E_c(T)$ with $c>0$, then $[\alpha]$ is transverse K\"ahler on $S$.
 \item Under the hypotheses of (3), if each restriction $[\alpha]|_Y$ is transverse nef, then $[\alpha]$ is transverse nef on $S$.
\end{enumerate}
\end{prop}

\begin{proof}
\emph{\bf (1).} Suppose first that $Y$ is smooth. Near $Y$, extend a smooth basic potential for the given positive representative on $Y$ and add a sufficiently large multiple of the squared distance to $Y$ for an invariant metric. In a tubular neighborhood, the squared distance is smooth and basic. Its transverse complex Hessian along $Y$ is positive in the normal directions and vanishes on tangent directions. The tangential positivity of the chosen representative then gives a transverse K\"ahler form on a smaller neighborhood.

For singular $Y$, the distance function $d_g(\cdot,Y)$ using the $\mathbb T$ invariant metric $g$, is not smooth, so we proceed by induction on its smooth strata,
as in \cite[Proposition~3.3(i)]{DP}. Choose local smooth basic
extensions $\phi_j$ of the given potential on $Y$ such that
$\alpha+\ddbarb\phi_j\ge 2c\omega$ on smaller transverse
neighborhoods. Set
$$
 u_j=\phi_j+\varepsilon(\delta^2-|z^j|^2).
$$
For $\varepsilon>0$ sufficiently small,
$\alpha+\ddbarb u_j\ge c\omega$. On the transverse boundary
$|z^j|=\delta$, choose $k$ whose compact core contains the point.
Then
$$
 (\delta^2-|z^j|^2)-(\delta^2-|z^k|^2)
 \le -c_\delta<0.
$$
Since $\phi_j=\phi_k$ on $Y$, shrinking the neighborhood of
$Y$ gives $u_j\le u_k-\varepsilon c_\delta/2$ on these overlaps.
Thus the regularized maximum of the $u_j$, with smoothing
parameter smaller than $\varepsilon c_\delta/4$, patches
smoothly while preserving strict positivity. Repeating this construction across the strata and using the
regularized maximum, we obtain a smooth strictly
$\alpha$-plurisubharmonic potential near $Y$. Since the local
potentials and the barrier functions are basic, their regularized maximum is also basic.

\smallskip
\emph{\bf (2).} Let $\varphi_j$ be basic potentials for smooth representatives that are positive on neighborhoods $U_j$ of $Y_j$.
By Lemma~\ref{lem:regularization lemma}, choose a basic quasi-plurisubharmonic function $\psi$ with logarithmic poles along $Y_2$, smooth elsewhere, and $\ddbarb\psi\ge-A\omega$.
For $0<t\ll1$, the potentials
$$
u=\phi_1+t\psi,\qquad v=\phi_2
$$
satisfy $\alpha+\ddbarb u>0$ on $U_1\setminus Y_2$
and $\alpha+\ddbarb v>0$ on $U_2$.

Choose $C\gg1$ so that $u>v-C+1$ near the outer
boundary of a sufficiently small neighborhood of $Y_2$.
Since $\psi\to-\infty$ along $Y_2$, after shrinking
this neighborhood if necessary, we have $u<v-C-1$ near $Y_2$.
Consequently,
$$
\phi=\widetilde{max}_{\frac12}(u,v-C)
$$
agrees with $u$ near the outer boundary and with
$v-C$ near $Y_2$. Hence $\phi$ extends smoothly
across the chosen neighborhoods while preserving
$\alpha+\ddbarb\phi>0$. Since both potentials are
basic, so is their regularized maximum. 
This gives a smooth basic potential near $Y_1\cup Y_2$.

For the nef assertion, apply the K\"ahler case to $[\alpha+\varepsilon\omega]$ for each $\varepsilon>0$, with $\omega$ a fixed transverse K\"ahler form.

\smallskip
\emph{\bf (3).} Apply Theorem~\ref{log approx} to $T$, taking the loss of positivity smaller than half its strict lower bound. Write the resulting transverse K\"ahler current as $\alpha+\ddbarb\psi$. Its potential has logarithmic poles along a foliated subvariety $Z$ and is smooth elsewhere. The required inclusion $Z\subseteq E_c(T)$ for some $c>0$ allows us to apply (1) and (2) to obtain a basic potential $\varphi_U$ that gives a transverse K\"ahler representative on a neighborhood $U$ of $Z$.

On a smaller neighborhood of $Z$, glue $\psi$ and $\varphi_U-C$ by a regularized maximum. For large $C$, the maximum agrees with $\psi$ near the outer boundary and with $\varphi_U-C$ near $Z$. The resulting smooth basic potential $\varphi$ satisfies $\alpha+\ddbarb\varphi>0$ on $S$.

\smallskip
\emph{\bf (4).} Apply (3) to $[\alpha+\varepsilon\omega]$ and $T+\varepsilon\omega$. Adding a smooth form leaves the Lelong numbers unchanged, and each restricted class becomes transverse K\"ahler. Let $\varepsilon$ tend to zero.
\end{proof}

\begin{proof}[\bf Proof of Theorem~\ref{main theorem}]
The cone $\mathcal K_\xi$ is open, convex, and contained in $\mathcal P_\xi$. It suffices to prove that it is relatively closed in $\mathcal P_\xi$. Let $[\alpha]\in\overline{\mathcal K}_\xi\cap\mathcal P_\xi$. We argue by induction on the transverse dimension $p$ that $[\alpha]|_W$ is transverse K\"ahler for each irreducible foliated subvariety $W\subseteq S$. In transverse dimension zero the positivity condition is vacuous.  Proposition~\ref{gluing}(2) handles finite unions, so without loss of generality we can assume that $W$ is irreducible.

Let $W$ have transverse dimension $p>0$, and let $\mu:\widetilde W\to W$ be a transverse resolution as in Section~\ref{sec:blow up}. Then $\widetilde W$ is homologically orientable and transversely K\"ahler, $[\mu^*\alpha]$ is transverse nef, and
$$
 \int_{\widetilde W}(\mu^*\alpha)^p\wedge\widetilde\eta
 =\int_W\alpha^p\wedge\eta>0.
$$
Write $\mu=\pi|_{\widetilde W}$ and take a homogeneous coordinate function $F\in\sO(C(S))$ of weight $\lambda>0$ nonzero at a point of $W_{\rm reg}$. As in Theorem \ref{mass concentration}, let
$f=F|_S$, $a_\lambda=\lambda/\pi$, and $D=\operatorname{Div}(\mu^*f)$.
By \eqref{eq:basic-PL}, the basic Poincar\'e - Lelong formula
\[
 [D]=a_\lambda\mu^*\omega+d_b d_b^c\log|\mu^*f|_{\mu^*h}^2 .
\]
Here $D\ne\varnothing$ by pairing with $\mu^*\omega^{p-1}\wedge\widetilde\eta$
and using $\int_{\widetilde W}\mu^*\omega^p\wedge\widetilde\eta>0$.
As $\mu^*[\alpha]$ is nef with positive top intersection, Proposition \ref{appl. of approx}
gives $\Theta\in\mu^*[\alpha]$ with $\Theta\ge\delta[D]$, after absorbing
multiplicities in $\delta>0$. In degree one its potential is an $L^1$ subsequential limit of the potentials in (3.4), normalized by $\sup\varphi_\varepsilon=0$. Since $\widetilde W$ lies in no exceptional divisor, the logarithmic terms in
$\rho$ restrict to it. We obtain
\begin{align*}
 T_0&=\Theta-\delta d_b d_b^c\log|\mu^*f|_{\mu^*h}^2
            \ \ge\ \delta a_\lambda\,\mu^*\omega,\\
 \widetilde T&=T_0+\delta a_\lambda d_b d_b^c(\rho|_{\widetilde W})
            \ \ge\ \delta a_\lambda\,\widehat\omega|_{\widetilde W},
            \qquad \widetilde T\in\mu^*[\alpha].
\end{align*}

 where $\widehat\omega$ is the tranverse K\"ahler form constructed on $\widetilde{W}$, just as in Theorem \ref{thm:bigness}. Write $\widetilde T=\mu^*\alpha+\ddbarb\widetilde\psi
\ge\varepsilon\widehat\omega$, with $\tilde{\psi}=\delta a_\la \rho|_{\tilde{W}}$ and $\varepsilon=\delta a_\la>0$.
Apply Theorem \ref{log approx} on $\widetilde W$ with
$\gamma=\varepsilon\widehat\omega$. Choosing $k$ so that
$\delta_k<\varepsilon/2$, we obtain
$$
\mu^*\alpha+\ddbarb\widetilde\psi_k
\ge(\varepsilon-\delta_k)\widehat\omega
\ge\frac{\varepsilon}{2}\widehat\omega,
$$
where $\widetilde\psi_k$ is smooth outside a proper foliated
analytic set $Z_k$ and tends to $-\infty$ along $Z_k$.

Let $B\subsetneq W$ contain $W_{\rm sing}$ and the locus over
which $\mu$ is not an isomorphism. By Lemma~3.1, add a
sufficiently small logarithmic pole along $\mu^{-1}(B)$,
if nonempty, preserving strict positivity. The resulting
potential descends to a smooth strictly $\alpha$-plurisubharmonic
function $u$ on $W\smallsetminus P$, where
$P=B\cup\mu(Z_k)$ is proper foliated analytic.
Properness of $\mu$ gives $u\to-\infty$ along $P$ and we have $\dim P<\dim W.$
Induction hypothesis supplies a positive representative near $P$.
The tubular extension and regularized-maximum argument of
Proposition \ref{gluing} then give a positive representative near $W$.

Taking $W=S$ proves relative closedness. Since $\mathcal K_\xi$ is also relatively open and connected, it is the component containing $[\tfrac12d\eta]$.
\end{proof}

\begin{thm}\label{thm:kahler cone}
Let $(S,\sF,\eta)$ be a compact, connected Sasaki manifold, let $\chi$ be any transverse K\"ahler form, and let $[\alpha]\in H_B^{1,1}(S,\RR)$. The following conditions are equivalent.
\begin{enumerate}[(i)]
 \item The class $[\alpha]$ is transverse K\"ahler.
 \item For every $Y\in\mathcal V_\xi$ of transverse dimension $p$ and every $1\leq k\leq p$,
 $$\int_Y\alpha^k\wedge\chi^{p-k}\wedge\eta>0.$$
 \item For every $Y\in\mathcal V_\xi$ of transverse dimension $p$ and every $t\geq 0$,
 $$\int_Y(\alpha+t\chi)^p\wedge\eta>0.$$
\end{enumerate}
\end{thm}
\begin{proof}
A positive representative implies (ii). Expanding the power $(\al+t\chi)^p$ in (iii) gives (ii)$\Rightarrow$(iii). Conversely, choose $t_0$ large enough that $\alpha+t_0\chi>0$. By (iii) the entire segment $[\alpha+t\chi]$, $0\leq t\leq t_0$, lies in $\mathcal P_\xi$. Since its endpoint at $t_0$ belongs to $\mathcal K_\xi$, Theorem~\ref{main theorem} places the whole segment in that component. In particular, $[\alpha]\in\mathcal K_\xi$.
\end{proof}

\begin{thm}\label{thm:mixed-nef}
Let $S$ and $\chi$ be as in Theorem~\ref{thm:kahler cone}. A class $[\alpha]\in H_B^{1,1}(S,\RR)$ is transverse nef if and only if, for every $Y\in\mathcal V_\xi$ of transverse dimension $p$ and every $1\leq k\leq p$,
$$\int_Y\alpha^k\wedge\chi^{p-k}\wedge\eta\geq0.$$
\end{thm}
\begin{proof}
Necessity follows by continuity from Theorem~\ref{thm:kahler cone}(ii). Conversely, expand $(\alpha+\varepsilon\chi)^k\wedge\chi^{p-k}$. All its integrated terms are nonnegative, and the term $\varepsilon^k\int_Y\chi^p\wedge\eta$ is strictly positive. Thus $[\alpha+\varepsilon\chi]$ is transverse K\"ahler for every $\varepsilon>0$ by Theorem~\ref{thm:kahler cone}. Taking the limit proves nefness.
\end{proof}

The preceding theorem tests transverse nefness using mixed intersection
numbers with a single fixed transverse K\"ahler form. The criterion below
is less convenient in practice, since for each irreducible foliated
subvariety $Y\subseteq S$ of transverse dimension $p\geq1$, one must
verify
$$
  \int_Y \alpha\wedge\chi^{p-1}\wedge\eta\geq0
$$
for every transverse K\"ahler class $[\chi]$. We state this criterion
separately because each of its inequalities is linear in $[\alpha]$.
Thus each pair $(Y,[\chi])$ defines a closed half-space, and the
intersection of these half-spaces is precisely the transverse nef cone.
The same description also identifies its dual as the closed convex cone
generated by the basic cohomology classes of the currents
$[Y]\wedge\chi^{\dim_\CC Y-1}$. We give a short proof by considering the
variation of intersection numbers along the ray $[\omega+t\alpha]$.
This differs from the argument for the corresponding K\"ahler result
in~\cite[Theorem~4.3]{DP}.

\begin{thm}\label{thm:nef cone character}
Let $S$ be a compact, connected Sasaki manifold. A class $[\alpha]\in H_B^{1,1}(S,\RR)$ is transverse nef if and only if
\begin{equation}\label{ineq:nef integ}
 \int_Y\alpha\wedge\chi^{p-1}\wedge\eta\geq 0
\end{equation}
for every transverse K\"ahler form $\chi$ and every $Y\in\mathcal V_\xi$ of transverse dimension $p$. Under the basic Poincar\'e pairing, the dual of $\overline{\mathcal K}_\xi$ is the closed convex cone in $H_B^{n-1,n-1}(S,\RR)$ generated by the classes
\begin{equation}\label{coll:dual nef}
 \big\{[Y]\wedge\chi^{\dim_\CC Y-1}\big\}_B .
\end{equation}
\end{thm}
\begin{proof}
A transverse nef class satisfies \eqref{ineq:nef integ} by approximation with transverse K\"ahler classes. Conversely, fix a transverse K\"ahler form $\omega$, and let $[0,T)$ be the maximal interval starting at $0$ on which $[\omega+t\alpha]$ is transverse K\"ahler. For each $Y\in\mathcal V_\xi$ of transverse dimension $p$, set
$$F_Y(t)=\int_Y(\omega+t\alpha)^p\wedge\eta.$$
For $0\leq t<T$, apply \eqref{ineq:nef integ} to a positive representative of $[\omega+t\alpha]$. This gives
$$F_Y'(t)=p\int_Y\alpha\wedge(\omega+t\alpha)^{p-1}\wedge\eta\geq 0.$$
If $T<\infty$, then $F_Y(T)\geq F_Y(0)>0$ for every $Y$. The segment up to and including $T$ lies in $\mathcal P_\xi$. By Theorem~\ref{main theorem}, its endpoint belongs to $\mathcal K_\xi$, contradicting openness and maximality. Thus $T=\infty$. For every $\varepsilon>0$ the class $[\alpha+\varepsilon\omega]=\varepsilon[\omega+\varepsilon^{-1}\alpha]$ is transverse K\"ahler, so $[\alpha]$ is transverse nef.

Let $C$ denote the closed convex cone generated by \eqref{coll:dual nef}. Its dual is cut out by \eqref{ineq:nef integ}, since the pairing with each generator is precisely the integral in that inequality. Hence $C^\vee=\overline{\mathcal K}_\xi$, and the finite-dimensional bipolar theorem gives $C=\overline{\mathcal K}_\xi^\vee$.
\end{proof}

\subsection{Proof of the main theorem}
We now use homogeneous functions on the Sasaki cone to reduce mixed intersections to top self-intersections of lower-dimensional foliated subvarieties.

\begin{proof}[\bf Proof of Theorem~\ref{thm:main theorem 1}]
Fix the transverse K\"ahler form $\omega=\tfrac12 d\eta$. We use the
equivariant embedding of the affine cone $C(S)\cup\{o\}$ described in
Section~\ref{sec:blow up}. Choose coordinates on the ambient space
$\CC^N$ so that the vertex $o$ maps to the origin and the torus acts
diagonally. The restrictions of the coordinate functions to the cone
are homogeneous holomorphic functions whose only common zero is $o$.
Thus, for every $x\in S$, there is such a function $F$ with $F(x)\ne0$.
Its Reeb weight $\mu$ is positive: indeed,
$F(r,x)=r^\mu F(1,x)$ tends to $F(o)=0$ as $r\downarrow0$.

By Example~\ref{ex:line} and Lemma~\ref{lem:cone-function},
$F|_S$ defines a basic holomorphic section of the line bundle
$L_\mu=S\times\CC$ equipped with the unitary connection
$\nabla^\mu=d-\ii\mu\eta$. With our normalization, its first Chern form is
\[
  c_{1,B}(L_\mu,h)
  =\frac{\ii}{2\pi}(-\ii\mu\,d\eta)
  =\frac{\mu}{\pi}\,\omega.
\]
We write $\lambda=\mu/\pi$ for the coefficient of $\omega$ in this formula.

Let $Y\subseteq S$ be an irreducible foliated subvariety of transverse complex dimension $p$, allowing $Y=S$. Fix $1\leq k\leq p$ and write
\[
  I_k(Y)=\int_Y\alpha^k\wedge\omega^{p-k}\wedge\eta.
\]
If $p>k$, choose $x\in Y_{\mathrm{reg}}$ and a homogeneous coordinate function $F$ with $F(x)\ne0$. Its divisor $H$ does not contain $Y$.
By Theorem~\ref{thm:one-divisor},
\[
  \int_{Y\cdot H}\omega^{p-1}\wedge\eta
  =\lambda\int_Y\omega^p\wedge\eta>0.
\]
Thus $Y\cdot H$ is a nonempty effective cycle. Write
$Y\cdot H=\sum_j m_jY_j$, where $m_j>0$ and each $Y_j$ has transverse dimension $p-1$. Applying the same theorem with
$\gamma=\alpha^k\wedge\omega^{p-k-1}$ gives
\[
  I_k(Y)=\frac{1}{\lambda}\sum_j m_j I_k(Y_j).
\]

In particular, let $F_i\in\sO(C(S))$ with $\sL_\xi(F_i|_S)=\mu_iF_i|_S,\, \la_i=\frac{\mu_i}{\pi}$  and $H_i=\{F_i|_S^{-1}(0)\}$, such that $H_1,\ldots,H_{p-k}$ meet the successive
intersection cycles properly then $[[H_i]]_B=\lambda_i[\omega]$ in basic
cohomology, iteration gives
\begin{equation}\label{eq:main-formula}
  \int_Y\alpha^k\wedge\omega^{p-k}\wedge\eta
  =\frac{1}{\lambda_1\cdots\lambda_{p-k}}
   \int_{Y\cdot H_1\cdots H_{p-k}}\alpha^k\wedge\eta.
\end{equation}
For the numerical criterion, we may choose the next divisor separately
on each irreducible component $Y_j$. Induction on $p-k$ therefore writes
$I_k(Y)$ as a sum, with strictly positive coefficients, of top
intersections $\int_Z\alpha^k\wedge\eta$ over irreducible foliated
subvarieties $Z$ of transverse dimension $k$.

Suppose first that all top intersections are strictly positive.
Then $I_k(Y)>0$ for every $Y$ and every $1\leq k\leq p$.
The mixed-intersection criterion of Theorem~\ref{thm:kahler cone}
implies that $[\alpha]$ is transverse K\"ahler. Conversely, a transverse
K\"ahler representative restricts to a positive form on the regular
locus of every such $Y$, so each top intersection is strictly positive.
This proves~$(1)$.

Now suppose that all top intersections are nonnegative. The same
induction gives $I_k(Y)\geq0$ for every $Y$ and $k$. Hence, for every
$\varepsilon>0$,
\[
  \int_Y(\alpha+\varepsilon\omega)^p\wedge\eta
  =\varepsilon^p\int_Y\omega^p\wedge\eta
   +\sum_{k=1}^{p}\binom{p}{k}\varepsilon^{p-k}I_k(Y)>0.
\]
By~$(1)$, $[\alpha+\varepsilon\omega]$ is transverse K\"ahler for every
$\varepsilon>0$. Letting $\varepsilon\downarrow0$ proves that $[\alpha]$
is transverse nef. The converse follows by continuity of each top
intersection on the closure of the transverse K\"ahler cone.
\end{proof}

\end{document}